\pdfoutput=1
\documentclass[11pt]{article}

\usepackage[utf8]{inputenc}
\usepackage[T1]{fontenc}
\usepackage[margin=1in]{geometry}
\usepackage{amsmath,amssymb,amsthm,mathtools,bm}
\usepackage{booktabs}
\usepackage{graphicx}
\usepackage[hidelinks]{hyperref}
\usepackage[capitalize,noabbrev]{cleveref}
\crefname{assumption}{Assumption}{Assumptions}
\Crefname{assumption}{Assumption}{Assumptions}

\theoremstyle{plain}
\newtheorem{theorem}{Theorem}
\newtheorem{lemma}{Lemma}
\newtheorem{proposition}{Proposition}
\newtheorem{corollary}{Corollary}
\theoremstyle{definition}
\newtheorem{assumption}{Assumption}
\newtheorem{remark}{Remark}

\newcommand{\R}{\mathbb{R}}

\newcommand{\spec}{\rho}                 
\newcommand{\T}{^{\mathsf{T}}}

\newcommand{\psd}{\succeq 0}
\newcommand{\pd}{\succ 0}

\title{Inexact Policy Iteration for the Undiscounted LQR:
Explicit Constants, Error Floors, and a Certified
Value-to-Policy Switching Rule}

\author{C\'esar Rodr\'iguez, \quad V\'ictor Sosa, \quad Jorge Becerril\\[3pt]
\normalsize Tecnologico de Monterrey, Escuela de Ingenier\'ia y Ciencias,\\
\normalsize Campus Estado de M\'exico, Mexico\\
\normalsize \texttt{\{a01746119, vsosa, jorge.becerril\}@tec.mx}}
\date{}

\begin{document}
\maketitle

\begin{abstract}
In adaptive and reinforcement-learning schemes for the
linear--quadratic regulator (LQR), policy iteration (PI) runs on
policy evaluations computed from data, and hence inexact. Existing
analyses of this inexact iteration bound the resulting error only from
above, and those based on input-to-state stability (ISS) assert the
existence of comparison functions that cannot be evaluated for a given
plant. For the undiscounted discrete-time LQR, with errors of size
$\delta$ entering at the policy-evaluation oracle, we show that the
gain and closed-loop-cost error floors are of orders $\Theta(\delta)$
and $\Theta(\delta^{2})$, where the upper bounds are matched from below by an
admissible oracle, so neither exponent can be improved. All constants
are explicit in $(A,B,Q,R)$ and the Riccati solution $P^{\star}$, and
can be estimated conservatively from any upper bound on
$\lVert P^{\star}\rVert$. These constants define a ball around the optimal gain on
which every gain is stabilizing with a uniform margin, and on which the
inexact iteration is invariant and converges linearly to those floors.
The same constants certify a threshold for switching from value
iteration to PI that delivers a stabilizing initial gain. The guarantees extend to $Q$-function learning
with an oracle of no fixed sign, and Lyapunov-based safety
certificates built from the inexact value matrix remain valid with
explicitly degraded margins. Numerical experiments on an inverter
benchmark and on 200 random instances confirm both exponents and show that
the lower bound is attained up to a factor of two.
\end{abstract}

\medskip
\noindent\textbf{Keywords:} Policy iteration; linear--quadratic
regulator; robustness; inexact oracles; reinforcement learning;
switched warm start; safety certificates.

\section{Introduction}\label{sec:intro}
Value iteration (VI) and policy iteration (PI) are well understood for
the discrete-time linear--quadratic regulator (LQR). VI converges
monotonically to the stabilizing solution of the discrete algebraic
Riccati equation (DARE) from the zero matrix under stabilizability and
detectability \cite{LancasterRodman1995,Kiumarsi2018}; PI, started from
a stabilizing gain, is Newton's method on the Riccati residual and
converges quadratically \cite{Hewer1971,Kleinman1968}. These results,
however, assume that every policy is evaluated exactly. In the
adaptive-critic and $Q$-learning schemes built on these recursions
\cite{BradtkeYdstieBarto1994,LewisVrabie2009} this assumption does not
hold: the evaluation is computed from data, or by a truncated Lyapunov
solve, and is therefore \emph{inexact}. This paper studies the question
that the designer of such a scheme has to answer: how accurate must each
evaluation be, and what does a given accuracy guarantee?

Related work follows several lines. One of them views the iteration as a dynamical system driven by the error and
proves input-to-state stability (ISS): for Kleinman's iteration in
continuous time \cite{PangBianJiang2022}, for Hewer's iteration in
discrete time with the disturbance entering at the evaluation of the
action-value matrix \cite{PangJiang2021}, for discrete-time VI and PI
under model-parameter uncertainty \cite{SongWuIannelli2024}, with
related analyses of identification-based PI
\cite{SongIannelli2025,SongIannelli2024}, and for inexact VI in the
stochastic LQR \cite{Cui2025}. A second line is algorithmic: for finite Markov decision processes PI is a semismooth Newton method with a local quadratic rate \cite{Gargiani2022}, VI and PI for the LQR converge exponentially on the
semidefinite cone \cite{Lee2022}, and Kleinman's iteration with
inexactly solved Lyapunov equations has been studied as an inexact
Newton method \cite{Feitzinger2009}. A third removes the stabilizing
initial gain that PI requires: by homotopy continuation
\cite{FanXiong2025}, by a $\lambda$-weighted combination of the VI and
PI backups \cite{Yang2023}, by a data-driven VI that needs no admissible
initial policy \cite{Cui2025}, or by \emph{hybrid iteration}, which runs
VI until a stabilizing policy is reached and then hands over to PI
\cite{Gao2022,Qasem2023}. Closest to the present paper, Krauth, Tu and
Recht analyse approximate PI with an arbitrary oracle for the
action-value matrix, and their Appendix~B.2 already supplies closed-form
constants: an admissible per-step accuracy, a uniform bound on the
iterates and their stability margin, and a final gain error
\cite{KrauthTuRecht2019}. Sample-complexity analyses quantify the amount
of data needed to reach a given accuracy in the policy evaluation \cite{KrauthTuRecht2019} or in the identified model \cite{Dean2020}.

The ISS results certify that comparison functions
$\beta\in\mathcal{KL}$ and $\gamma\in\mathcal{K}$ exist for which the
iterate error is bounded by $\beta(e_0,\ell)+\gamma(\delta)$, but not in
a form that can be evaluated for a concrete plant, so the guarantee
cannot be used to size a data window, set a critic's stopping tolerance,
or certify a switching rule. Constants of this kind are provided by
\cite{KrauthTuRecht2019}. In addition, to the best of our knowledge,
every guarantee in this literature is \emph{one-sided}: an upper bound
on the residual error with no indication that its order is correct, so
that a sharp analysis cannot be distinguished from a very conservative
one.

This paper addresses both gaps locally around the optimal gain
$K^{\star}$. The error enters at the \emph{policy-evaluation oracle},
which returns the cost matrix $P_K$ of the current gain to accuracy
$\delta$. This is the error model of
\cite{PangJiang2021,KrauthTuRecht2019}, as opposed to a perturbation of
$(A,B)$ \cite{SongWuIannelli2024} or an additive disturbance on the VI
recursion \cite{Cui2025}. Our contributions are the following.
\begin{enumerate}
\item[(i)] \Cref{thm:inexactPI} gives a ball
of radius $\bar r$ around $K^{\star}$ on which every gain is stabilizing
with a uniform margin, and an accuracy $\bar\delta$ below which the
inexact iteration stays in that ball and converges linearly to a gain
floor of order $\delta$ and a cost floor of order $\delta^{2}$. Every
constant is explicit in $(A,B,Q,R)$ and the DARE solution $P^{\star}$,
and can be estimated conservatively from an upper bound on
$\lVert P^{\star}\rVert$ alone, before the optimum is known.
\item[(ii)] The two floors differ in order for a
structural reason: the improvement map is Lipschitz in the evaluation,
so the gain inherits the error linearly, while a remainder-free
expansion of the cost around $K^{\star}$ (\Cref{lem:expansion}) makes the
closed-loop cost quadratic in the gain error. \Cref{prop:sharp} matches
both orders from below, with an admissible oracle and explicit
constants. The floors are therefore $\Theta(\delta)$ and
$\Theta(\delta^{2})$, and no sharper analysis can improve the
exponents.
\item[(iii)] The oracle may return an indefinite matrix, as a
least-squares critic can: dropping the sign condition
costs a factor at most $2$ in the certified radius and at most $4$ in the
admissible accuracy, and leaves the exponents unchanged (\Cref{rem:psd}). The
guarantees also transfer to the action-value ($Q$-function) level used
in model-free learning, with an explicit constant (\Cref{cor:mfH}).
\item[(iv)] The same constants give a
threshold for switching from VI to PI at which the handover gain is
provably stabilizing, as exact PI requires
(\Cref{prop:basin}). Entering the certified ball of
\Cref{thm:inexactPI} is a strictly stronger property, for which we
give a separate test whose residual is observable and free of
$P^{\star}$, although its threshold still involves the optimal
constants. Finally, Lyapunov and invariant-set safety certificates
built from the learned value matrix remain valid under the evaluation
error, with explicitly degraded margins (\Cref{prop:safehat}).
\end{enumerate}

The closest antecedent to this work is \cite{KrauthTuRecht2019}, and in one respect
it is the stronger result: it is finite-time and holds from an
arbitrary stabilizing initial gain, whereas \Cref{thm:inexactPI}
is local. The main difference is the lower bound: neither
\cite{KrauthTuRecht2019} nor the ISS line bounds the attainable error
from below, whereas \Cref{prop:sharp} does, which makes it possible to
measure the conservatism of the upper bounds. The two analyses also
differ in how the admissible per-step accuracy degrades with
conditioning. In \cite{KrauthTuRecht2019} it scales as the $19/2$-th
power of $\varrho:=\min\{\lambda_{\min}(Q),\lambda_{\min}(R)\}/L$, where
the constant $L$ of their Theorem~2.2 satisfies $L\ge2\lVert V_0\rVert$
and $V_0$ is the value matrix of the initial gain. Since
$P^{\star}\preceq P_K$ for every stabilizing $K$, we have
$\lVert V_0\rVert\ge\lVert P^{\star}\rVert$, hence
$\varrho\le1/(2\kappa)$ with
$\kappa:=\lVert P^{\star}\rVert/\lambda_{\min}(Q)$. In the notation of
\cref{sec:prelim}, the admissible accuracy is at worst
$\bar\delta=1/(8c_1^{2}\mu\kappa^{2})$, and the bounds
$a^{2}\le\kappa-1$ and $\mu\le\lVert R\rVert+b^{2}\lambda_Q\kappa$ of
\Cref{rem:estimates} give
\[
\bar\delta\;\ge\;
\frac{\lambda_R^{2}}{8b^{2}(\kappa-1)\big(\lVert R\rVert
	+b^{2}\lambda_Q\kappa\big)\kappa^{2}}
=\Theta(\kappa^{-4})
\qquad\text{against}\qquad
\varrho^{19/2}\;\le\;2^{-19/2}\kappa^{-19/2},
\]
so that the exponents differ by $11/2$. On the plant of
\cref{sec:numerical}, where $\mu$ does not grow with $\kappa$ and
$a^{2}\ll\kappa$, the two penalties are $\kappa^{-2}=1.23\times10^{-8}$
and $\varrho^{19/2}=2.7\times10^{-58}$, the latter evaluated at the most
favourable admissible value $\lVert V_0\rVert=\lVert P^{\star}\rVert$.
The comparison concerns exponents only, and it sets a local statement
against a global one, so part of the difference is the price of
starting from an arbitrary gain.

The lower bound also distinguishes the cost floor from earlier quadratic
bounds. That the cost degrades quadratically is not new in itself: Mania,
Tu and Recht bound the suboptimality gap of certainty-equivalent LQ
control by the square of the model error \cite{ManiaTuRecht2019},
and Simchowitz and Foster give matching upper and lower bounds for
online LQR, with the lower bound taken minimax over a neighbourhood of
instances \cite{SimchowitzFoster2020}. In both works, however, the plant
is perturbed and the lower bound is statistical, ranging over instances
and over estimators of the model. Here the plant is fixed and only the
evaluation is perturbed; \Cref{prop:sharp} is a deterministic statement
over the oracles admissible at a given accuracy.

The switching rule likewise builds on an existing idea. Handing over
from VI to PI is the principle of hybrid iteration
\cite{Gao2022,Qasem2023}; we add a certificate, namely an
explicit margin with which the switching test is guaranteed to fire and
to return a stabilizing gain. Homotopy continuation \cite{FanXiong2025} and the composite
Bellman operator of \cite{Yang2023} reach a stabilizing start by other
means; the latter requires a tuning parameter, and its convergence
guarantees do not account for evaluation errors. The rule certified
here, by contrast, leaves both recursions unchanged and only determines
when to switch.

The organization of the paper is as follows. \Cref{sec:prelim} fixes the setting and the standing constants,
\cref{sec:lemmas} proves the four lemmas from which the subsequent results follow,
\cref{sec:main} contains the main theorem and the matching lower
bounds, and \cref{sec:consequences} draws three consequences.
\Cref{sec:numerical} confirms both exponents numerically, shows that
the lower bound is attained up to a factor of $2$, and traces the
remaining conservatism to the value-gap constant of
\Cref{lem:valuegap}; it also shows that on nearly marginally stable
plants part of the smallness of the certified basin cannot be removed
by sharper bounds.

\section{Preliminaries}\label{sec:prelim}
Consider the discrete-time linear system and undiscounted quadratic
cost
\begin{equation}\label{eq:plant}
x_{k+1}=Ax_k+Bu_k,\qquad
J(x_0,u)=\sum_{k=0}^{\infty}\big(x_k\T Qx_k+u_k\T Ru_k\big),
\end{equation}
with $x_k\in\R^{n}$, $u_k\in\R^{m}$, $R\pd$.

\begin{assumption}\label{ass:stab}
$(A,B)$ is stabilizable.
\end{assumption}

\begin{assumption}[Positive-definite state weight]\label{ass:Qpd}
$Q\pd$.
\end{assumption}

\Cref{ass:Qpd} implies detectability of $(A,Q^{1/2})$ and is the
standard setting of the quantitative LQR literature
\cite{KrauthTuRecht2019,Dean2020,Fazel2018}. 

Under \cref{ass:stab,ass:Qpd} the DARE has a unique stabilizing
solution $P^{\star}\pd$ with optimal gain
$K^{\star}=(R+B\T P^{\star}B)^{-1}B\T P^{\star}A$
\cite{LancasterRodman1995}. For $P\psd$ define the \emph{greedy gain}
\begin{equation}\label{eq:greedy}
K_P:=(R+B\T PB)^{-1}B\T PA .
\end{equation}
\emph{Value iteration} is the recursion
$P_{\ell+1}=Q+A\T P_\ell A-A\T P_\ell B(R+B\T P_\ell B)^{-1}B\T P_\ell
A$ from $P_0=0$, which satisfies
$0\preceq P_\ell\preceq P_{\ell+1}\preceq P^{\star}$ and
$P_\ell\to P^{\star}$ \cite{LancasterRodman1995,Kiumarsi2018}.
\emph{Policy iteration} alternates the evaluation equation
\begin{equation}\label{eq:PIeval}
P_K=Q+K\T RK+A_K\T P_KA_K,\qquad A_K:=A-BK\ \text{Schur-stable},
\end{equation}
with the improvement $K^{+}=K_{P_K}$; from a stabilizing $K_0$ it
converges monotonically and locally quadratically \cite{Hewer1971}.
The two are combined by a \emph{hybrid} VI$\to$PI scheme in the spirit of hybrid iteration \cite{Gao2022,Qasem2023}, here with a spectral switching test: fix a margin $\varepsilon_{\mathrm{stab}}\in(0,1)$ and
run value iteration from $P_0=0$, forming at each sweep the greedy gain
$K_{P_\ell}$ of \eqref{eq:greedy} and testing whether
\begin{equation}\label{eq:switch}
\spec\big(A-BK_{P_\ell}\big)\;\le\;1-\varepsilon_{\mathrm{stab}} .
\end{equation}
Value iteration stops at the first index at which \eqref{eq:switch}
holds, and policy iteration or, where the evaluation is supplied by an
oracle, its inexact counterpart \eqref{eq:inexactimp} takes over from
the greedy gain of that sweep:
\[
\ell^{\star}:=\min\big\{\ell\ge1:\;
\spec\big(A-BK_{P_\ell}\big)\le1-\varepsilon_{\mathrm{stab}}\big\},
\qquad
K_0:=K_{P_{\ell^{\star}}} .
\]

The scheme combines the global convergence of value iteration, where no stabilizing
initial gain is required, with the quadratic terminal rate of policy
iteration. 

Finally, the \emph{action-value
(Q-function) matrix} of a stabilizing gain $K$ is
\begin{equation}\label{eq:HK}
H_K=\begin{bmatrix}Q&0\\[2pt]0&R\end{bmatrix}
+\begin{bmatrix}A\T\\[2pt] B\T\end{bmatrix}P_K
\begin{bmatrix}A& B\end{bmatrix}
=\begin{bmatrix}H_{xx}&H_{xu}\\[2pt]
H_{ux}&H_{uu}\end{bmatrix},
\qquad H_{uu}=R+B\T P_K B\;\succeq\;R ,
\end{equation}
so that the model-based improvement coincides with
$K^{+}=H_{uu}^{-1}H_{ux}$, computable from $H_K$ alone
\cite{BradtkeYdstieBarto1994}.

\paragraph{Notation and standing constants.}
Write
\[
A_{\star}:=A-BK^{\star},\qquad
S:=R+B\T P^{\star}B,\qquad
\lambda_Q:=\lambda_{\min}(Q),\qquad
\lambda_R:=\lambda_{\min}(R),
\]
\[
\mu:=\lVert S\rVert,\qquad
a:=\lVert A_{\star}\rVert,\qquad
b:=\lVert B\rVert,\qquad
\kappa:=\frac{\lVert P^{\star}\rVert}{\lambda_Q}\;(\ge1),
\]
where $\lVert\cdot\rVert$ is the spectral norm. That $\kappa\ge1$
follows from the policy form of the DARE,
\begin{equation}\label{eq:DAREpolicy}
P^{\star}
=Q+K^{\star\T}RK^{\star}+A_{\star}\T P^{\star}A_{\star}
\;\succeq\;Q\;\succeq\;\lambda_Q I .
\end{equation}
Finally, put
\begin{equation}\label{eq:eta}
\eta:=\max_{\lVert w\rVert=1}
\lVert B\T w\rVert\;\lVert A_{\star}\T w\rVert\;\in\;[0,ab],
\end{equation}
the largest simultaneous alignment of a single direction $w$ with the
ranges of $B$ and of $A_{\star}$; it is computable from
$(A,B,K^{\star})$ alone. One has $\eta>0$ precisely when $B\neq0$ and
$A_{\star}\neq0$: were $\eta=0$, every unit $w$ would lie in
$\ker B\T$ or in $\ker A_{\star}\T$, forcing
$\R^{n}=\ker B\T\cup\ker A_{\star}\T$, and a vector space is never the
union of two proper subspaces.

On the space $\mathbb S^{n}$ of real symmetric $n\times n$ matrices endowed with the
Frobenius inner product, define the Stein (or discrete Lyapunov) operator and
the norm of its inverse,
\[
\mathcal L_{A}(X):=X-A\T XA,
\qquad
\nu:=\big\lVert\mathcal L_{A_{\star}}^{-1}\big\rVert_{F},
\]
where $\lVert\cdot\rVert_{F}$ also denotes the induced operator norm.
The operator $\mathcal L_{A_{\star}}$ is invertible because $A_{\star}$
is Schur-stable. Like
$a$ and $\eta$, $\nu$ depends only on $(A,B,K^{\star})$, and it
can be computed exactly: in any orthonormal basis of
$\mathbb S^{n}$ the operator $\mathcal L_{A_{\star}}$ is an
$\tfrac{n(n+1)}{2}\times\tfrac{n(n+1)}{2}$ matrix, and $\nu$ is the
reciprocal of its smallest singular value.

For a gain $K$ write $\Delta:=K-K^{\star}$ and note that
$A_K= A-BK$ can be written as $A_K=A_{\star}-B\Delta$. When $A_K$ is Schur-stable, $P_K$ denotes the unique
positive-semidefinite solution of \eqref{eq:PIeval}. Set
\begin{equation}\label{eq:constants}
\begin{gathered}
c_1:=\frac{ab}{\lambda_R},\qquad
\nu_r:=\frac{\nu}{1-\nu\big(2ab\,r+b^{2}r^{2}\big)},\\[2pt]
c_2(r):=\mu\min\big\{\sqrt{m\wedge n}\;\nu_r,\;2\kappa^{2}\big\},\\[2pt]
\bar r:=\min\Big\{\sqrt{\tfrac{\lambda_Q}{2\mu}},\;
\tfrac{1}{2c_1c_2(\bar r)}\Big\},\qquad
c_2:=c_2(\bar r),\qquad
\bar\delta:=\frac{\bar r}{2c_1},
\end{gathered}
\end{equation}
with $m\wedge n:=\min\{m,n\}$ and the convention $\nu_r:=+\infty$ when the
denominator is nonpositive. The radius $\bar r$ is thus defined
implicitly, as a fixed point of the map
$r\mapsto\min\{\sqrt{\lambda_Q/(2\mu)},\,1/(2c_1c_2(r))\}$, and this
definition is well posed. Since $\nu_r$, and with it $c_2(r)$, is
nondecreasing in $r$, the map is nonincreasing, and since
$c_2(r)\le2\mu\kappa^{2}$ for every $r$, it takes values in
$[\underline r,\sqrt{\lambda_Q/(2\mu)}\,]$ with
$\underline r:=\min\{\sqrt{\lambda_Q/(2\mu)},1/(4c_1\mu\kappa^{2})\}$. A
continuous nonincreasing map of an interval into itself has exactly one
fixed point, which can be computed by bisection, so $\bar r$ exists and
is unique.

These quantities are computable once $P^{\star}$ is known; as shown in
\Cref{rem:estimates}, they can also be estimated conservatively from any
upper bound on $\lVert P^{\star}\rVert$, the constants from above and
the radius and accuracy from below.

\section{Four Lemmas with Explicit Constants}\label{sec:lemmas}

\begin{lemma}[Gain perturbation]\label{lem:gaindiff}
For all $P,P'\psd$,
\begin{equation}\label{eq:gaindiff}
K_P-K_{P'}
=(R+B\T PB)^{-1}B\T (P-P')\,(A-BK_{P'}) ,
\end{equation}
and in particular, taking $P'=P^{\star}$,
\begin{equation}\label{eq:gainlip}
\lVert K_P-K^{\star}\rVert \;\le\; c_1\,\lVert P-P^{\star}\rVert
\qquad\text{for every } P\psd .
\end{equation}
\end{lemma}
\begin{proof}
By definition of the greedy gains, $(R+B\T PB)K_P=B\T PA$ and
$(R+B\T P'B)K_{P'}=B\T P'A$. Hence
\begin{align*}
(R+B\T PB)\,(K_P-K_{P'})
&= B\T PA-(R+B\T PB)K_{P'}\\
&= B\T PA-(R+B\T P'B)K_{P'}-B\T (P-P')B\,K_{P'}\\
&= B\T (P-P')A - B\T (P-P')B\,K_{P'}\\
&= B\T (P-P')(A-BK_{P'}),
\end{align*}
which is \eqref{eq:gaindiff}. Multiplying by $(R+B\T PB)^{-1}$, whose
spectral norm is at most $1/\lambda_R$ because $R+B\T PB\succeq R$, and
using $\lVert A-BK^{\star}\rVert=a$, $\lVert B\rVert=b$ gives
\eqref{eq:gainlip}.
\end{proof}

\begin{lemma}[Exact second-order expansion around the optimum]
\label{lem:expansion}
For every gain $K$, with $\Delta=K-K^{\star}$,
\begin{equation}\label{eq:expansion}
Q+K\T RK+A_K\T P^{\star}A_K \;=\; P^{\star}+\Delta\T S\,\Delta .
\end{equation}
\end{lemma}
\begin{proof}
First, notice that
\begin{equation}\label{eq:BPAstar}
B\T P^{\star}A_{\star}
= B\T P^{\star}A-B\T P^{\star}BK^{\star}
= (R+B\T P^{\star}B)K^{\star}-B\T P^{\star}BK^{\star}
= R\,K^{\star},
\end{equation}
where the middle step uses the definition
$K^{\star}=(R+B\T P^{\star}B)^{-1}B\T P^{\star}A$. Expanding
$A_K=A_{\star}-B\Delta$ and $K=K^{\star}+\Delta$,
\begin{align*}
A_K\T P^{\star}A_K
&= A_{\star}\T P^{\star}A_{\star}
 -\Delta\T B\T P^{\star}A_{\star}
 -A_{\star}\T P^{\star}B\,\Delta
 +\Delta\T B\T P^{\star}B\,\Delta,\\
K\T RK
&= K^{\star\T}RK^{\star}
 +\Delta\T RK^{\star}+K^{\star\T}R\,\Delta
 +\Delta\T R\,\Delta .
\end{align*}
Adding these two equations, and using the identity
$\Delta\T RK^{\star}-\Delta\T B\T P^{\star}A_{\star}=0$ together with its
transpose, given by \eqref{eq:BPAstar}, we cancel the cross terms obtaining
\[
Q+K\T RK+A_K\T P^{\star}A_K
= \big(Q+K^{\star\T}RK^{\star}
+A_{\star}\T P^{\star}A_{\star}\big)
+\Delta\T \big(R+B\T P^{\star}B\big)\Delta
= P^{\star}+\Delta\T S\Delta,
\]
where \eqref{eq:DAREpolicy} was used in the last step.
\end{proof}

By \Cref{lem:expansion}, the optimal value matrix penalizes a
suboptimal gain through the quadratic form $\Delta\T S\Delta$, with no
higher-order remainder. The next two lemmas follow from this identity.

\begin{lemma}[Uniform stability margin and inverse Stein bound]
\label{lem:margin}
Let $\theta\in[0,1)$ and suppose
$\mu\,\lVert\Delta\rVert^{2}\le\theta\lambda_Q$. Then
\begin{equation}\label{eq:lyapmargin}
A_K\T P^{\star}A_K-P^{\star}\;\preceq\;-(1-\theta)\,Q ,
\end{equation}
so $A_K$ is Schur, and moreover, with
$\gamma_\theta^{2}:=1-(1-\theta)\lambda_Q/\lVert P^{\star}\rVert\in[0,1)$,
\begin{equation}\label{eq:specmargin}
\spec(A_K)\le\gamma_\theta,
\qquad
\lVert A_K^{\,t}\rVert^{2}\le \kappa\,\gamma_\theta^{2t}\quad(t\ge0),
\qquad
\sum_{t\ge0}\lVert A_K^{\,t}\rVert^{2}\le\frac{\kappa^{2}}{1-\theta}.
\end{equation}
Consequently $\mathcal L_{A_K}$ is invertible with
$\lVert\mathcal L_{A_K}^{-1}\rVert_{F}\le\kappa^{2}/(1-\theta)$. A second,
independent bound on the same operator holds whenever
$\lVert\Delta\rVert\le r$ and $\nu\big(2ab\,r+b^{2}r^{2}\big)<1$, namely
\[
\big\lVert\mathcal L_{A_K}^{-1}\big\rVert_{F}\;\le\;\nu_r .
\]
\end{lemma}
\begin{proof}
Since
$\Delta\T S\Delta\preceq\lVert S\rVert\,\lVert\Delta\rVert^{2}I
=\mu\lVert\Delta\rVert^{2}I\preceq\theta\lambda_Q I\preceq\theta Q$,
\Cref{lem:expansion} gives
\[
A_K\T P^{\star}A_K-P^{\star}
=-Q-K\T RK+\Delta\T S\Delta
\;\preceq\;-Q+\theta Q
=-(1-\theta)Q ,
\]
which is \eqref{eq:lyapmargin}. Because
$Q\succeq\lambda_Q I\succeq(\lambda_Q/\lVert P^{\star}\rVert)P^{\star}$,
this yields $A_K\T P^{\star}A_K\preceq\gamma_\theta^{2}P^{\star}$, and
iterating, $(A_K^{\,t})\T P^{\star}A_K^{\,t}
\preceq\gamma_\theta^{2t}P^{\star}$ for all $t\ge0$. Combining with
$P^{\star}\succeq\lambda_Q I$ (lower bound, \eqref{eq:DAREpolicy}) and
$P^{\star}\preceq\lVert P^{\star}\rVert I$ (upper bound),
\[
\lambda_Q\,\lVert A_K^{\,t}x\rVert^{2}
\le (A_K^{\,t}x)\T P^{\star}(A_K^{\,t}x)
\le \gamma_\theta^{2t}\,x\T P^{\star}x
\le \gamma_\theta^{2t}\,\lVert P^{\star}\rVert\,\lVert x\rVert^{2}
\quad\text{for all }x,
\]
i.e.\ $\lVert A_K^{\,t}\rVert^{2}\le\kappa\gamma_\theta^{2t}$. Summing
the geometric series,
$\sum_{t}\lVert A_K^{\,t}\rVert^{2}
\le\kappa/(1-\gamma_\theta^{2})
=\kappa\lVert P^{\star}\rVert/\big((1-\theta)\lambda_Q\big)
=\kappa^{2}/(1-\theta)$. Finally,
$\spec(A_K)^{t}\le\lVert A_K^{\,t}\rVert
\le\sqrt{\kappa}\,\gamma_\theta^{t}$ for every $t$ forces
$\spec(A_K)\le\gamma_\theta<1$.

For the two bounds on $\mathcal L_{A_K}^{-1}$: since $A_K$ is Schur, the
inverse is given by the convergent series
$\mathcal L_{A_K}^{-1}(X)=\sum_{t\ge0}(A_K\T)^{t}XA_K^{\,t}$, and
$\lVert(A_K\T)^{t}XA_K^{\,t}\rVert_{F}
\le\lVert A_K^{\,t}\rVert^{2}\lVert X\rVert_{F}$, so
$\lVert\mathcal L_{A_K}^{-1}\rVert_{F}
\le\sum_{t}\lVert A_K^{\,t}\rVert^{2}$, which is the third bound of
\eqref{eq:specmargin}. For the second, $A_K=A_{\star}-B\Delta$ gives the
exact expansion
\[
\big(\mathcal L_{A_K}-\mathcal L_{A_{\star}}\big)(X)
=A_{\star}\T XB\Delta+\Delta\T B\T XA_{\star}-\Delta\T B\T XB\Delta ,
\]
and $\lVert MXN\rVert_{F}\le\lVert M\rVert\,\lVert X\rVert_{F}\,\lVert
N\rVert$ applied to each term yields
$\lVert\mathcal L_{A_K}-\mathcal L_{A_{\star}}\rVert_{F}
\le2ab\lVert\Delta\rVert+b^{2}\lVert\Delta\rVert^{2}$. When $\nu$ times
this quantity is smaller than $1$, which $\lVert\Delta\rVert\le r$ and
$\nu(2ab\,r+b^{2}r^{2})<1$ guarantee, the Neumann
series for
$\big(I+\mathcal L_{A_{\star}}^{-1}(\mathcal
L_{A_K}-\mathcal L_{A_{\star}})\big)^{-1}$ converges and
$\lVert\mathcal L_{A_K}^{-1}\rVert_{F}\le\nu_r$.
\end{proof}

Taking $\theta=0$, hence $\Delta=0$, in the first of these bounds gives
$\nu\le\kappa^{2}$. The two branches of the minimum defining $c_2(r)$ in
\eqref{eq:constants} thus provide different
estimates of one quantity, the first through the decay of $A_K$ and the
second through the conditioning of $\mathcal L_{A_{\star}}$.

\begin{lemma}[Two-sided quadratic value gap]\label{lem:valuegap}
Under the hypotheses of \Cref{lem:margin},
\begin{equation}\label{eq:valuegap}
0\;\preceq\;P_K-P^{\star}
=\sum_{t\ge0}(A_K\T)^{t}\,\Delta\T S\Delta\,A_K^{\,t},
\end{equation}
and the value gap is of second order in $\lVert\Delta\rVert$ from both sides:
\begin{equation}\label{eq:valuegaptwo}
\lambda_R\,\lVert\Delta\rVert^{2}
\;\le\;\lVert P_K-P^{\star}\rVert
\;\le\;\mu\min\Big\{\sqrt{m\wedge n}\;\nu_r,\;
\frac{\kappa^{2}}{1-\theta}\Big\}\,\lVert\Delta\rVert^{2}.
\end{equation}
The lower bound needs only that $A_K$ be Schur; the first branch of the
upper bound needs only the second hypothesis of \Cref{lem:margin}, which
by itself already forces $A_K$ to be Schur.
\end{lemma}
\begin{proof}
Subtracting \eqref{eq:expansion} from the evaluation equation
\eqref{eq:PIeval} gives the discrete Lyapunov equation
\[
(P_K-P^{\star})-A_K\T (P_K-P^{\star})A_K=\Delta\T S\Delta\;\psd .
\]
Since $A_K$ is Schur by \Cref{lem:margin}, this equation has a unique
solution, given by the convergent series in \eqref{eq:valuegap}, which
is positive semidefinite term by term. Bounding the series in norm,
$\lVert P_K-P^{\star}\rVert
\le\lVert\Delta\T S\Delta\rVert\sum_{t}\lVert A_K^{\,t}\rVert^{2}
\le\mu\lVert\Delta\rVert^{2}\cdot\kappa^{2}/(1-\theta)$ by
\eqref{eq:specmargin}, which is the second branch. For the first, read
the same equation as
$\mathcal L_{A_K}(P_K-P^{\star})=\Delta\T S\Delta$ and apply
\Cref{lem:margin} in its Neumann form:
\[
\lVert P_K-P^{\star}\rVert
\le\lVert P_K-P^{\star}\rVert_{F}
\le\nu_r\lVert\Delta\T S\Delta\rVert_{F}
\le\sqrt{m\wedge n}\;\nu_r\,\mu\lVert\Delta\rVert^{2},
\]
the last step because $\Delta\T S\Delta$ is positive semidefinite of rank
at most $m\wedge n$, so that its Frobenius norm is at most
$\sqrt{m\wedge n}$ times its spectral norm, and
$\lVert\Delta\T S\Delta\rVert\le\mu\lVert\Delta\rVert^{2}$. Under the
second hypothesis of \Cref{lem:margin} alone $A_K$ is still Schur:
along the segment $K_t:=K^{\star}+t\Delta$, $t\in[0,1]$, which lies in
the ball of radius $r$, the Neumann condition holds, so every
$\mathcal L_{A_{K_t}}$ is invertible; an eigenvalue $\lambda$ of
$A_{K_t}$ on the unit circle would make $1-\lvert\lambda\rvert^{2}=0$ an
eigenvalue of $\mathcal L_{A_{K_t}}$ (take $X=2\operatorname{Re}(zz^{\mathsf H})$
with $z$ a left eigenvector), so by continuity of the spectrum no
eigenvalue leaves the open unit disk on the way from the Schur matrix
$A_{K_0}=A_{\star}$ to $A_{K_1}=A_K$. For $m=1$ the
factor $\sqrt{m\wedge n}$ equals $1$. For the lower bound, retain only the $t=0$ term of
the series: since every term is positive semidefinite,
$P_K-P^{\star}\succeq\Delta\T S\Delta\succeq\lambda_{\min}(S)\,\Delta\T\Delta$,
and $\lambda_{\min}(S)\ge\lambda_R$ because $S=R+B\T P^{\star}B\succeq R$.
As $X\succeq Y\succeq0$ implies $\lVert X\rVert\ge\lVert Y\rVert$ and
$\lVert\Delta\T\Delta\rVert=\lVert\Delta\rVert^{2}$, this gives
$\lVert P_K-P^{\star}\rVert\ge\lambda_R\lVert\Delta\rVert^{2}$; only the
convergence of the series (i.e. $A_K$ Schur-stable) was used.
\end{proof}

\section{Inexact Policy Iteration: Main Result}\label{sec:main}
In the inexact iteration, at step $\ell$ the
evaluation oracle returns a symmetric $\widehat P_\ell\psd$ with
\begin{equation}\label{eq:oracle}
\big\lVert \widehat P_\ell-P_{K_\ell}\big\rVert\;\le\;\delta ,
\end{equation}
and the improvement uses the contaminated matrix,
\begin{equation}\label{eq:inexactimp}
K_{\ell+1}\;=\;K_{\widehat P_\ell}
\;=\;(R+B\T \widehat P_\ell B)^{-1}B\T \widehat P_\ell A .
\end{equation}
Exact policy iteration is the case $\delta=0$. The sign condition on
$\widehat P_\ell$ gives slightly better constants; \Cref{rem:psd} shows
how to remove it.

\begin{theorem}[Inexact policy iteration]\label{thm:inexactPI}
Let \Cref{ass:stab,ass:Qpd} hold and let $c_1,c_2,\bar r,\bar\delta$ be
as in \eqref{eq:constants}. Suppose
\[
e_0:=\lVert K_0-K^{\star}\rVert\le\bar r
\qquad\text{and}\qquad
\delta\le\bar\delta .
\]
Then the inexact iteration \eqref{eq:inexactimp} with oracle
\eqref{eq:oracle} satisfies, for every $\ell\ge0$, with
$e_\ell:=\lVert K_\ell-K^{\star}\rVert$:
\begin{enumerate}
\item[(i)] \emph{(Invariance and uniform margin.)} $e_\ell\le\bar r$;
every $K_\ell$ is stabilizing; and
$\spec(A_{K_\ell})^{2}\le1-\lambda_Q/\big(2\lVert P^{\star}\rVert\big)$.
\item[(ii)] \emph{(One-step recursion.)}
$e_{\ell+1}\;\le\;c_1c_2\,e_\ell^{2}+c_1\delta$.
\item[(iii)] \emph{(Linear convergence to an $O(\delta)$ floor.)}
$e_\ell\;\le\;2^{-\ell}e_0+2c_1\delta$; in particular
$\limsup_{\ell\to\infty}e_\ell\le 2c_1\delta$.
\item[(iv)] \emph{(Quadratic cost floor.)}
$\limsup_{\ell\to\infty}\big\lVert P_{K_\ell}-P^{\star}\big\rVert
\;\le\;4\,c_1^{2}c_2\,\delta^{2}$: the closed-loop cost
degrades only as $O(\delta^{2})$.
\end{enumerate}
More generally, (i)--(iv) hold with $\bar r$ replaced by any
$r\in(0,\bar r]$, $\bar\delta$ by $r/(2c_1)$ and $c_2$ by
$c_2(r)\le c_2$; in particular the ball of radius $r$ is invariant.
For $\delta=0$, item (ii) reads $e_{\ell+1}\le c_1c_2e_\ell^{2}$ and the
theorem recovers Hewer's local quadratic convergence \cite{Hewer1971}
with the explicit basin $\lVert K_0-K^{\star}\rVert\le\bar r$.
\end{theorem}

\begin{proof}
We prove (i) and (ii) jointly by induction on $\ell$.

\emph{Base case.} For (i), $e_0\le\bar r$ holds by hypothesis and since
$\bar r\le\sqrt{\lambda_Q/(2\mu)}$ by \eqref{eq:constants}, we have
$\mu e_0^{2}\le\lambda_Q/2$, so \Cref{lem:margin} applies with
$\theta=\tfrac12$: $K_0$ is stabilizing with the spectral margin stated
in (i). For (ii), we have that
\[
e_{1}
=\lVert K_{\widehat P_0}-K^{\star}\rVert
\;\le\;c_1\lVert\widehat P_0-P^{\star}\rVert
\;\le\;c_1\big(\lVert\widehat P_0-P_{K_0}\rVert
+\lVert P_{K_0}-P^{\star}\rVert\big)
\;\le\;c_1\delta+c_1c_2\,e_0^{2},
\]
where the first inequality follows from \Cref{lem:gaindiff} with
$P=\widehat P_0$, and the last from the upper bound of
\Cref{lem:valuegap} with $\theta=\tfrac12$ and $r=\bar r$, which equals
$c_2=c_2(\bar r)$ by \eqref{eq:constants}.

\emph{Induction step.} Assume $e_\ell\le\bar r$. As in the base case,
\Cref{lem:margin} applies with $\theta=\tfrac12$, hence $K_\ell$ is
stabilizing with
$\spec(A_{K_\ell})^{2}\le1-\lambda_Q/\big(2\lVert P^{\star}\rVert\big)$.
For (ii) we proceed as in the base case: \Cref{lem:valuegap} with
$\theta=\tfrac12$ and $r=\bar r$ gives
\begin{equation}\label{eq:vgstep}
\lVert P_{K_\ell}-P^{\star}\rVert\;\le\;c_2\,e_\ell^{2},
\end{equation}
and together with \Cref{lem:gaindiff} we obtain
\[
e_{\ell+1}
=\lVert K_{\widehat P_\ell}-K^{\star}\rVert
\;\le\;c_1\lVert\widehat P_\ell-P^{\star}\rVert
\;\le\;c_1\big(\lVert\widehat P_\ell-P_{K_\ell}\rVert
+\lVert P_{K_\ell}-P^{\star}\rVert\big)
\;\le\;c_1\delta+c_1c_2\,e_\ell^{2}.
\]

Finally, for the invariance, we bound the two terms above separately:
$c_1c_2e_\ell^{2}\le (c_1c_2\bar r)\,\bar r\le\tfrac12\bar r$ because
$\bar r\le1/(2c_1c_2)$ by \eqref{eq:constants}, and
$c_1\delta\le c_1\bar\delta=\tfrac12\bar r$ by definition of
$\bar\delta$. Hence $e_{\ell+1}\le\bar r$, which completes the
induction.

\emph{(iii).} On the invariant ball, (ii) implies the linear recursion
$e_{\ell+1}\le(c_1c_2\bar r)\,e_\ell+c_1\delta
\le\tfrac12\,e_\ell+c_1\delta$. Working backwards,
\[
e_\ell\;\le\;2^{-\ell}e_0+c_1\delta\sum_{j=0}^{\ell-1}2^{-j}
\;\le\;2^{-\ell}e_0+2c_1\delta .
\]

\emph{(iv).} Combine \eqref{eq:vgstep} with (iii):
$\limsup_\ell\lVert P_{K_\ell}-P^{\star}\rVert
\le c_2\,(2c_1\delta)^{2}=4c_1^{2}c_2\,\delta^{2}$, which is at most
$8\mu\kappa^{2}c_1^{2}\delta^{2}$.

\emph{General radius.} For $r\in(0,\bar r]$ the same induction runs on
the ball of radius $r$: \Cref{lem:margin} applies because
$r\le\sqrt{\lambda_Q/(2\mu)}$, \Cref{lem:valuegap} gives
$\lVert P_{K_\ell}-P^{\star}\rVert\le c_2(r)e_\ell^{2}$, and
$c_1c_2(r)e_\ell^{2}\le c_1c_2(r)\,r\cdot r\le(c_1c_2\bar r)\,r\le r/2$
and $c_1\delta\le r/2$, the middle step because $r\mapsto c_2(r)\,r$ is
nondecreasing; the contraction factor is again at most $\tfrac12$.
\end{proof}

The two floors in items (iii) and (iv) of \Cref{thm:inexactPI} are upper
bounds, so on their own they leave open whether the exponents $1$ and
$2$ are properties of the iteration or artifacts of the estimates. The
next proposition settles this question: there is an oracle that is
admissible in the sense of \eqref{eq:oracle} and drives the iterates to
floors of the same order, with explicit constants.

\begin{proposition}[Matching lower bounds]\label{prop:sharp}
Let \Cref{ass:stab,ass:Qpd} hold, assume $B\neq0$ and $A_{\star}\neq0$,
and let $\eta$ be as in \eqref{eq:eta}. Put
\begin{equation}\label{eq:lowconst}
\underline\delta:=\frac{\eta}{2ab}\,\bar\delta\;\in\;(0,\bar\delta\,],
\qquad
\underline c:=\frac{\eta}{2\big(\mu+2b^{2}\underline\delta\big)}\;>\;0 .
\end{equation}
Then for every $\delta\in(0,\underline\delta\,]$ and every $K_0$ with
$e_0\le\bar r$ there is an oracle satisfying \eqref{eq:oracle}, returning
at every step a positive-semidefinite matrix at distance exactly $\delta$
from $P_{K_\ell}$, for which the iterates of \eqref{eq:inexactimp} obey
\begin{equation}\label{eq:sharp}
\liminf_{\ell\to\infty}e_\ell\;\ge\;\underline c\,\delta,
\qquad
\liminf_{\ell\to\infty}\big\lVert P_{K_\ell}-P^{\star}\big\rVert
\;\ge\;\lambda_R\,\underline c^{\,2}\,\delta^{2}.
\end{equation}
\end{proposition}
\begin{proof}
Let $w$ be a unit vector attaining the maximum in \eqref{eq:eta} and let
the oracle return $\widehat P_\ell:=P_{K_\ell}+\delta\,ww\T$ at every
step. This is admissible: $\widehat P_\ell$ is symmetric, positive
semidefinite as a sum of two positive-semidefinite matrices, and
$\lVert\widehat P_\ell-P_{K_\ell}\rVert=\delta\lVert ww\T\rVert=\delta$.
Since $\delta\le\underline\delta\le\bar\delta$, \Cref{thm:inexactPI}
applies: $e_\ell\le\bar r$ and $A_{K_\ell}$ is Schur-stable for every $\ell$, and
$\lVert D_\ell\rVert\le c_2e_\ell^{2}$ by \eqref{eq:vgstep}, where
$D_\ell:=P_{K_\ell}-P^{\star}$.

Next, by \Cref{lem:gaindiff} with $P=\widehat P_\ell$ and
$P'=P^{\star}$,
\[
K_{\ell+1}-K^{\star}
=\big(R+B\T\widehat P_\ell B\big)^{-1}
 B\T\big(D_\ell+\delta\,ww\T\big)A_{\star}.
\]
For invertible $M$ and any $X$, $\lVert X\rVert\le\lVert M\rVert\,\lVert
M^{-1}X\rVert$, so $\lVert M^{-1}X\rVert\ge\lVert X\rVert/\lVert M\rVert$.
Applying this with $M=R+B\T\widehat P_\ell B$, whose norm is at most
$\lVert S\rVert+b^{2}\lVert\widehat P_\ell-P^{\star}\rVert
\le\mu+b^{2}(\lVert D_\ell\rVert+\delta)$ and using the
reverse triangle inequality together with the fact that
$\lVert B\T ww\T A_{\star}\rVert
=\lVert B\T w\rVert\,\lVert A_{\star}\T w\rVert=\eta$ (since a rank-one matrix
$xy\T$ has norm $\lVert x\rVert\lVert y\rVert$) and
$\lVert B\T D_\ell A_{\star}\rVert\le ab\lVert D_\ell\rVert$ we get
\begin{equation}\label{eq:onesteplow}
e_{\ell+1}\;\ge\;
\frac{\eta\,\delta-ab\,\lVert D_\ell\rVert}
     {\mu+b^{2}\big(\lVert D_\ell\rVert+\delta\big)} .
\end{equation}

Next, write $\bar e:=\limsup_\ell e_\ell$, so $\bar e\le2c_1\delta$ by
\Cref{thm:inexactPI}(iii). From $\bar\delta=\bar r/(2c_1)$ and
$\bar r\le1/(2c_1c_2)$ we get $\bar\delta\le1/(4c_1^{2}c_2)$, whence
\begin{equation}\label{eq:twoconseq}
c_2\bar e^{2}\le4c_1^{2}c_2\delta^{2}\le\delta,
\qquad
ab\,c_2\bar e^{2}\le4ab\,c_1^{2}c_2\,\delta^{2}\le\tfrac{\eta}{2}\,\delta,
\end{equation}
the second because
$\delta\le\underline\delta=\eta\bar\delta/(2ab)\le\eta/(8ab\,c_1^{2}c_2)$.
Fix $\varepsilon>0$. For all $\ell$ large enough $e_\ell\le\bar e+\varepsilon$,
hence $\lVert D_\ell\rVert\le c_2(\bar e+\varepsilon)^{2}$; substituting this
single upper bound into the numerator and the denominator of
\eqref{eq:onesteplow} separately,
\[
e_{\ell+1}\;\ge\;
\frac{\eta\delta-ab\,c_2(\bar e+\varepsilon)^{2}}
     {\mu+b^{2}\big(c_2(\bar e+\varepsilon)^{2}+\delta\big)} .
\]
Letting $\varepsilon\downarrow0$ and using \eqref{eq:twoconseq},
\[
\liminf_{\ell\to\infty}e_\ell
\;\ge\;\frac{\eta\delta-ab\,c_2\bar e^{2}}{\mu+b^{2}(c_2\bar e^{2}+\delta)}
\;\ge\;\frac{\tfrac12\eta\,\delta}{\mu+2b^{2}\delta}
\;\ge\;\underline c\,\delta ,
\]
the last step because $\delta\le\underline\delta$. Finally, since every
$A_{K_\ell}$ is Schur-stable, the lower bound of \eqref{eq:valuegaptwo}
applies to each iterate, thus
$\liminf_\ell\lVert P_{K_\ell}-P^{\star}\rVert
\ge\lambda_R\big(\liminf_\ell e_\ell\big)^{2}
\ge\lambda_R\underline c^{\,2}\delta^{2}$.
\end{proof}

\begin{remark}\label{rem:sharpread}
	\Cref{thm:inexactPI} and \Cref{prop:sharp} together show that the gain
	floor is $\Theta(\delta)$ and the cost floor $\Theta(\delta^{2})$. The
	gain inherits the evaluation error linearly because the improvement map
	is Lipschitz in $P$ (\Cref{lem:gaindiff}), while the cost is exactly
	quadratic in the gain error around $K^{\star}$ by \Cref{lem:expansion};
	this is the matrix form of the quadratic growth of the LQR cost used in
	the policy-gradient analysis of \cite{Fazel2018}. One practical
	consequence is that the critic can be stopped early. Relative to
	$\lVert K^{\star}\rVert$ and $\lVert P^{\star}\rVert$, the cost error is
	smaller than the gain error by a further factor of order $\delta$, so
	any accuracy at which the gain error is acceptable already makes the
	loss of performance negligible.
	
	The constants are less tight than the exponents, especially for the
	cost. For
	the gain, the upper and lower floors are $2c_1\delta=2ab\delta/\lambda_R$
	and $\underline c\,\delta\simeq\eta\delta/(2\mu)$, whose ratio, about
	$4ab\,\mu/(\lambda_R\eta)$, involves no power of $\kappa$. For the cost,
	the ratio is governed by the value-gap constant $c_2$ of
	\eqref{eq:valuegaptwo}, that is, by the conditioning of the Stein
	operator at $A_{\star}$ when the $\nu$ branch is active. The
	conservatism of the analysis is therefore concentrated in $c_2$, and
	\cref{sec:numerical} shows that only a small part of the gap in the cost
	is slack in that constant; the rest comes from the iteration not
	visiting the worst admissible direction.
\end{remark}

\begin{remark}\label{rem:psd}
	The hypothesis $\widehat P_\ell\psd$ in \eqref{eq:oracle} can be
	dropped, which matters because least-squares critics return symmetric
	estimates with no sign guarantee. Within the induction of
	\Cref{thm:inexactPI} the gain $K_\ell$ is stabilizing, so
	$P_{K_\ell}\psd$ and \eqref{eq:oracle} gives
	$\widehat P_\ell\succeq-\delta I$. If, in addition,
	$b^{2}\delta\le\lambda_R/2$, then
	$R+B\T\widehat P_\ell B\succeq(\lambda_R/2)I$, so the improvement
	\eqref{eq:inexactimp} is well defined and
	$\lVert(R+B\T\widehat P_\ell B)^{-1}\rVert\le2/\lambda_R$. Since
	identity \eqref{eq:gaindiff} needs only the invertibility of
	$R+B\T PB$, the proof of \Cref{thm:inexactPI} goes through with
	$1/\lambda_R$ replaced by $2/\lambda_R$, and items (i)--(iv) hold with
	$c_1$, $\bar r$ and $\bar\delta$ replaced by
	\begin{equation}\label{eq:relaxed}
		\tilde c_1:=\frac{2ab}{\lambda_R}=2c_1,\quad
		\tilde r=\min\Big\{\sqrt{\tfrac{\lambda_Q}{2\mu}},
		\tfrac{1}{2\tilde c_1c_2(\tilde r)}\Big\},\quad
		\tilde\delta:=\frac{\tilde r}{2\tilde c_1},
	\end{equation}
	and $c_2$ by $c_2(\tilde r)$, where $\tilde r$ is again a fixed point,
	well posed by the argument following \eqref{eq:constants}. Since
	$c_2(\bar r/2)\le c_2(\bar r)$, the right-hand side of the fixed-point
	equation at $r=\bar r/2$ is at least
	\[
	\min\Big\{\sqrt{\lambda_Q/(2\mu)},\,\frac{1}{4c_1c_2(\bar r)}\Big\}
	\;\ge\;\frac{\bar r}{2},
	\]
	hence $\tilde r\ge\bar r/2$ and $\tilde\delta\ge\bar\delta/4$. Dropping the
	sign condition therefore costs at most a factor $2$ in the certified
	radius and $4$ in the admissible accuracy, and leaves the exponents
	unchanged. The side condition $b^{2}\delta\le\lambda_R/2$ is mild: for
	the data of \cref{sec:numerical} it reads $\delta\le3.20$, six orders of
	magnitude above $\bar\delta$. \Cref{prop:sharp} is unaffected, since its
	oracle is positive semidefinite, and \Cref{cor:mfH} does not use the
	sign condition at all, because the same Weyl-type argument applies to
	$\widehat H_{uu,\ell}$.
\end{remark}

\begin{remark}\label{rem:estimates}
	Any upper bound on $\lVert P^{\star}\rVert$, for instance the norm of
	the cost matrix of any stabilizing gain, yields conservative estimates
	of the constants in \eqref{eq:constants}. Overestimating $c_1,\mu,\kappa,c_2$
	underestimates $\bar r$ and $\bar\delta$, so every hypothesis of
	\Cref{thm:inexactPI} checked with estimates $\hat r\le\bar r$ and
	$\hat\delta\le\bar\delta$ implies the original one ($\hat r$ is then an
	admissible radius in the sense of the last part of the theorem), and
	every floor evaluated with the estimated constants dominates the true
	one. The bound on $\lVert P^{\star}\rVert$ gives $\kappa$ directly, and
	$\mu\le\lVert R\rVert+b^{2}\lVert P^{\star}\rVert$. The constants $c_1$
	and $\nu$ do not involve $P^{\star}$, but they involve $K^{\star}$
	through $A_{\star}$ and are therefore not available before the problem
	is solved. For $c_1$ this is harmless, since
	$\lVert K^{\star}\rVert\le\lVert A\rVert\,b\,\lVert P^{\star}\rVert/\lambda_R$
	gives $a\le\lVert A\rVert(1+b^{2}\lVert P^{\star}\rVert/\lambda_R)$. The
	constant $\nu$ enters $c_2(r)$ only through the minimum in
	\eqref{eq:constants} and can be discarded; what remains,
	$c_2\le2\mu\kappa^{2}$, is nondecreasing in $\mu$ and $\kappa$, and so
	are $\bar r^{-1}$ and $\bar\delta^{-1}$ computed from it.
	
	If $(A,B)$ are not available either, bounds follow from the
	action-value matrix $H_K$ of \eqref{eq:HK} at any stabilizing $K$. Using
	$P^{\star}\preceq P_K$, which by \eqref{eq:valuegap} requires only that
	$A_K$ be Schur, together with $P_K\succeq Q$ and \eqref{eq:DAREpolicy},
	one obtains
	\[
	a\le\sqrt{\kappa-1},\qquad
	\mu\le\lVert H_{K,uu}\rVert,\qquad
	b^{2}\le\frac{\lVert H_{K,uu}-R\rVert}{\lambda_Q},\qquad
	\lVert K^{\star}\rVert\le
	\frac{\sqrt{\lVert H_{K,uu}-R\rVert\,\lVert H_{K,xx}-Q\rVert}}{\lambda_R}.
	\]
	The first bound holds because \eqref{eq:DAREpolicy} gives
	$A_{\star}\T P^{\star}A_{\star}\preceq P^{\star}-Q$, hence
	$\lambda_Q\lVert A_{\star}x\rVert^{2}\le(\lVert P^{\star}\rVert-\lambda_Q)\lVert x\rVert^{2}$;
	the second because $S=R+B\T P^{\star}B\preceq R+B\T P_KB$; the third
	because $B\T P_KB\succeq\lambda_QB\T B$; and the fourth follows from
	$\lVert S^{-1}\rVert\le1/\lambda_R$ and Cauchy--Schwarz applied to
	$(P^{\star1/2}B)\T(P^{\star1/2}A)$. If only an estimate $\widehat H$
	with $\lVert\widehat H-H_K\rVert\le\delta_H$ is available, the same
	bounds hold with each norm computed from $\widehat H$ and increased by
	$\delta_H$. Moreover, since
	$P_K=\begin{bsmallmatrix}I\\-K\end{bsmallmatrix}\T
	H_K\begin{bsmallmatrix}I\\-K\end{bsmallmatrix}$, the matrix
	$\widehat P$ built in the same way from $\widehat H$ satisfies
	$\lVert P^{\star}\rVert\le\lVert P_K\rVert
	\le\lVert\widehat P\rVert+(1+\lVert K\rVert^{2})\delta_H$. Neither set
	of estimates dominates the other, and since both bound the same
	quantities, the smaller can be taken constant by constant. How much is
	lost depends on the plant: \cref{sec:numerical} finds the
	$P^{\star}$-free estimates informative on a well-conditioned instance
	and vacuous on the microgrid plant.
\end{remark}

\section{Consequences}\label{sec:consequences}

\subsection{A certified switching threshold for the \texorpdfstring{VI$\to$PI}{VI-to-PI} warm
start}
The next proposition certifies the switching rule \eqref{eq:switch}
with a computable threshold, so that the hybrid scheme
requires no stabilizing initial gain and no continuation path
\cite{Cui2025,FanXiong2025}.

\begin{proposition}\label{prop:basin}
Let \Cref{ass:stab,ass:Qpd} hold and define
\begin{equation}\label{eq:epsbar}
\bar\varepsilon\;:=\;
1-\sqrt{1-\frac{\lambda_Q}{2\lVert P^{\star}\rVert}}\;\in\;(0,1) .
\end{equation}
Then:
\begin{enumerate}
\item[(a)] Exact value iteration reaches the basin
$\mathcal G:=\{K:\lVert K-K^{\star}\rVert\le\bar r\}$ in finitely many
steps: $\lVert P_\ell-P^{\star}\rVert$ is nonincreasing with limit $0$,
and $K_{P_\ell}\in\mathcal G$ for all $\ell\ge\bar\ell$, where
$\bar\ell:=\min\{\ell:\;c_1\lVert P_\ell-P^{\star}\rVert\le\bar r\}
<\infty$.
\item[(b)] Every $K\in\mathcal G$ satisfies
$\spec(A_K)\le1-\bar\varepsilon$.
\item[(c)] $\bar\varepsilon\le1-\spec(A_{\star})$, and for every
$\varepsilon_{\mathrm{stab}}\in(0,\bar\varepsilon\,]$ the switching test
\eqref{eq:switch} fires no later than at the index $\bar\ell$
of part (a).
\end{enumerate}
\end{proposition}
\begin{proof}
(a) By the monotone convergence of VI (\cref{sec:prelim}),
$0\preceq P_\ell\preceq P_{\ell+1}\preceq P^{\star}$ and
$P_\ell\to P^{\star}$. Monotonicity gives
$0\preceq P^{\star}-P_{\ell+1}\preceq P^{\star}-P_{\ell}$, and for
positive-semidefinite matrices the spectral norm equals the largest
eigenvalue, which is monotone with respect to the semidefinite order;
hence $\lVert P^{\star}-P_{\ell+1}\rVert
\le\lVert P^{\star}-P_{\ell}\rVert\to0$. By \Cref{lem:gaindiff},
$\lVert K_{P_\ell}-K^{\star}\rVert\le c_1\lVert
P_\ell-P^{\star}\rVert$, so the defining inequality of $\bar\ell$ holds
from some finite index on and, by the monotonicity just
established, for all $\ell\ge\bar\ell$; thus
$K_{P_\ell}\in\mathcal G$ for $\ell\ge\bar\ell$.
(b) For $K\in\mathcal G$,
$\mu\lVert\Delta\rVert^{2}\le\mu\bar r^{2}\le\lambda_Q/2$ by
\eqref{eq:constants}, so \Cref{lem:margin} with $\theta=\tfrac12$ gives
$\spec(A_K)\le\gamma_{1/2}
=\sqrt{1-\lambda_Q/(2\lVert P^{\star}\rVert)}=1-\bar\varepsilon$.
(c) $K^{\star}\in\mathcal G$ trivially ($\Delta=0$), so (b) yields
$\spec(A_{\star})\le1-\bar\varepsilon$, i.e.\
$\bar\varepsilon\le1-\spec(A_{\star})$. Finally, for
$\ell\ge\bar\ell$ part (b) gives
$\spec(A-BK_{P_\ell})\le1-\bar\varepsilon
\le1-\varepsilon_{\mathrm{stab}}$, so the test \eqref{eq:switch} is
satisfied at $\bar\ell$ at the latest.
\end{proof}

Part (c) bounds the switching index from above, but the hybrid scheme
switches the first time the test fires, which can happen much earlier:
by part (b), passing the test is necessary but not sufficient for
membership in $\mathcal G$. On a plant that is itself Schur, even
$K_{P_0}=0$ passes, which is why the switching index is taken over
$\ell\ge1$. At the first trigger,
$K_{P_\ell}$ is stabilizing with margin $\varepsilon_{\mathrm{stab}}$,
which is all that exact PI requires \cite{Hewer1971}; in this
sense the warm start removes the need for a stabilizing initial gain, as
in \cite{Cui2025,FanXiong2025}. From $\bar\ell$ on, the hypothesis
$e_0\le\bar r$ of \Cref{thm:inexactPI} and \Cref{prop:sharp} also holds
(with $\tilde r$ in place of $\bar r$ under \Cref{rem:psd}), and with it
all the guarantees for inexact PI. Between the two indices the
scheme is an inexact PI started outside its certified basin; in
\cref{sec:numerical} it converges, but our guarantees do not cover that
phase.

The index $\bar\ell$ involves $P^{\star}$ and cannot be computed, but a
computable substitute is available at the cost of one Lyapunov solve per
sweep. Since $P_\ell\preceq P^{\star}\preceq P_K$ for every stabilizing
$K$, by \eqref{eq:valuegap}, and the spectral norm is monotone on the
semidefinite cone,
\[
\lVert P_\ell-P^{\star}\rVert\;\le\;g_\ell
\;:=\;\big\lVert P_{K_{P_\ell}}-P_\ell\big\rVert ,
\]
so that $c_1g_\ell\le\bar r$ implies $K_{P_\ell}\in\mathcal G$ by
\Cref{lem:gaindiff}. The inequality requires $P_\ell$ to be a VI
iterate, so the test is run before the handover. It is only slightly
conservative: for $\ell\ge\bar\ell$ we have
$c_1\lVert P_\ell-P^{\star}\rVert\le\bar r$, and \Cref{lem:gaindiff,lem:valuegap}
give $g_\ell\le(1+c_1c_2\bar r)\lVert P_\ell-P^{\star}\rVert\le
\tfrac32\lVert P_\ell-P^{\star}\rVert$, so the test fires after $\bar\ell$
by at most the number of sweeps that VI needs to reduce its residual by
a factor $3/2$. Each evaluation also provides the bound
$\lVert P_{K_{P_\ell}}\rVert\ge\lVert P^{\star}\rVert$, with which the
threshold $\bar r/c_1$ can be replaced by the estimate $\hat r/\hat c_1$
of \Cref{rem:estimates}.

Both \eqref{eq:switch} and value iteration use $(A,B)$. The model-free
results of the paper concern the PI phase, whose hypotheses are
guaranteed from $\bar\ell$ on. A data-driven warm start can use the
monitor of \Cref{rem:monitor} instead of the spectral test, but a
decrease observed along finitely many trajectories does not prove that
$A_K$ is Schur. Such a warm start is therefore monitored rather than
certified, and this is the only result of the paper that does not
carry over to the model-free setting.

\subsection{Model-free inexact policy iteration}
\Cref{thm:inexactPI} carries over to the $Q$-function level, where the
oracle returns a finite-accuracy estimate of the action-value
matrix \eqref{eq:HK}, the object estimated by
temporal-difference or least-squares critics
\cite{BradtkeYdstieBarto1994,LewisVrabie2009}.

\begin{corollary}[Model-free inexact policy iteration]\label{cor:mfH}
Let \Cref{ass:stab,ass:Qpd} hold and, for $r\in(0,\bar r]$, set
\begin{equation}\label{eq:c4}
c_4(r):=\frac{2}{\lambda_R}\Big(1+\lVert K^{\star}\rVert+\frac r2\Big),
\qquad
c_4:=c_4(\bar r),
\qquad
\delta_H^{\max}(r):=\min\Big\{\frac{\lambda_R}{2},\;\frac{r}{2c_4(r)}\Big\}.
\end{equation}
Suppose $e_0\le r$ and that at every step the estimator returns a
symmetric $\widehat H_\ell$ with
\[
\lVert\widehat H_\ell-H_{K_\ell}\rVert\;\le\;\delta_H
\;\le\;\delta_H^{\max}(r),
\]
the improvement being
$K_{\ell+1}=\big(\widehat H_{uu,\ell}\big)^{-1}\widehat H_{ux,\ell}$.
Then $e_\ell\le r$ for every $\ell$, and all conclusions (i)--(iv) of
\Cref{thm:inexactPI} hold with $\bar r$ replaced by $r$ and
$c_1\delta$ by $c_4(r)\delta_H$ throughout; in particular
$\limsup_\ell e_\ell\le2c_4(r)\delta_H$ and
$\limsup_\ell\lVert P_{K_\ell}-P^{\star}\rVert
\le4c_2c_4(r)^{2}\delta_H^{2}$. We write
$\delta_H^{\max}:=\delta_H^{\max}(\bar r)$.
\end{corollary}
\begin{proof}
Fix $\ell$ and write $H=H_{K_\ell}$, $\widehat H=\widehat H_\ell$, and
let $K':=H_{uu}^{-1}H_{ux}$ denote the exact improved gain. By
\eqref{eq:HK}, $H_{uu}^{-1}H_{ux}=(R+B\T P_{K_\ell}B)^{-1}B\T
P_{K_\ell}A$, so $K'$ coincides with the model-based improvement
$K_{P_{K_\ell}}$.

The inexact improvement is well defined. Indeed,
$H_{uu}\succeq R\succeq\lambda_R I$ and
$\lVert\widehat H_{uu}-H_{uu}\rVert\le\delta_H\le\lambda_R/2$, so Weyl's
inequality gives $\lambda_{\min}(\widehat H_{uu})\ge\lambda_R/2>0$; hence
$\widehat H_{uu}$ is invertible, with
$\lVert\widehat H_{uu}^{-1}\rVert\le2/\lambda_R$.

Multiplying through by $\widehat H_{uu}$ verifies the identity
\[
\widehat H_{uu}^{-1}\widehat H_{ux}-H_{uu}^{-1}H_{ux}
=\widehat H_{uu}^{-1}\Big[\big(\widehat H_{ux}-H_{ux}\big)
-\big(\widehat H_{uu}-H_{uu}\big)\,H_{uu}^{-1}H_{ux}\Big],
\]
hence, since the left-hand side is exactly $K_{\ell+1}-K'$ and the off-diagonal and diagonal blocks of
$\widehat H-H$ have norm at most $\lVert\widehat H-H\rVert\le\delta_H$,
\begin{equation}\label{eq:Hpert}
\lVert K_{\ell+1}-K'\rVert
\;\le\;\frac{2}{\lambda_R}\big(1+\lVert K'\rVert\big)\,\delta_H .
\end{equation}

We now argue by induction. Assume $e_\ell\le r$, which holds for
$\ell=0$. As in
the proof of \Cref{thm:inexactPI},
$\lVert K'-K^{\star}\rVert\le c_1\lVert
P_{K_\ell}-P^{\star}\rVert\le c_1c_2e_\ell^{2}
\le(c_1c_2\bar r)\,r\le r/2$, so
$\lVert K'\rVert\le\lVert K^{\star}\rVert+r/2$, thus
\eqref{eq:Hpert} is bounded by $c_4(r)\delta_H$. Therefore
\[
e_{\ell+1}\;\le\;\lVert K'-K^{\star}\rVert+\lVert K_{\ell+1}-K'\rVert
\;\le\;c_1c_2\,e_\ell^{2}+c_4(r)\,\delta_H ,
\]
and the invariance $e_{\ell+1}\le r$ follows from
$c_1c_2e_\ell^{2}\le r/2$ and
$c_4(r)\delta_H\le r/2$. The uniform margin follows from
$r\le\sqrt{\lambda_Q/(2\mu)}$ and the contraction factor from
$c_1c_2r\le c_1c_2\bar r\le\tfrac12$; the remaining items follow as in
the proof of \Cref{thm:inexactPI}, with $c_1\delta$ replaced by
$c_4(r)\delta_H$.
\end{proof}

With estimated constants, the corollary is applied at
$r=\hat r\le\bar r$ with $\hat c_4:=\tfrac{2}{\lambda_R}(1+\hat k+\hat
r/2)$ for an upper bound $\hat k\ge\lVert K^{\star}\rVert$. Then
$\hat c_4\ge c_4(\hat r)$, so the hypothesis
$\delta_H\le\hat r/(2\hat c_4)$ implies the one above, and the floors
$2\hat c_4\delta_H$ and $4\hat c_2\hat c_4^{2}\delta_H^{2}$ dominate the
true ones.

\begin{remark}\label{rem:rls}
	\Cref{cor:mfH} requires only the bound
	$\lVert\widehat H_\ell-H_{K_\ell}\rVert\le\delta_H$, which is the
	quantity controlled by least-squares theory; finite-data bounds of this
	type for least-squares policy evaluation in the LQR are given in \cite{KrauthTuRecht2019}. The corollary does not depend on how
	$\widehat H$ is produced, so any estimator with accuracy $\delta_H$
	inherits its guarantees, whether it is RLS over a sufficiently long
	window, an instrumental-variable method, or a model-based solve with an
	identified $\widehat A$ \cite{SongIannelli2025}.
	
	If the critic meets $\delta_H$ only with probability at least $1-\alpha$
	at each step, a union bound over $N$ steps, with no independence
	assumption, gives all bounds simultaneously with probability at least
	$1-N\alpha$; since the accuracy of least squares depends on $\alpha$
	only through $\log(1/\alpha)$, the choice $\alpha=\alpha_0/N$ adds
	$\log N$ to the logarithmic factor in the window length. The number
	$N$ is small: by \Cref{cor:mfH}, $e_N\le4c_4\delta_H$, twice the
	floor, as soon as $N\ge\log_2\big(e_0/(2c_4\delta_H)\big)$, which on
	the plant of \cref{sec:numerical} gives $N\le5$ over the certified
	range of \Cref{fig:floors}. For an unbounded horizon, the levels
	$\alpha_\ell=6\alpha_{0}/\big(\pi^{2}(\ell+1)^{2}\big)$ sum to
	$\alpha_{0}$.
\end{remark}

\subsection{Safety certificates from an inexact value matrix}
Closed-loop certificates built from $P_K$ remain valid when $P_K$ is
replaced by an inexact estimate, which provides a basis for the
Lyapunov-decrease monitors used online during model-free learning.

\begin{proposition}\label{prop:safehat}
Let \Cref{ass:Qpd} hold, let $K$ be a stabilizing gain with evaluation
matrix $P_K$, and let
$\widehat P=\widehat P\T$ satisfy
$\lVert\widehat P-P_K\rVert\le\delta_s$ with
\begin{equation}\label{eq:deltas}
\delta_s\;<\;\frac{\lambda_{\min}(Q)}{1+\lVert A_K\rVert^{2}} .
\end{equation}
Then:
\begin{enumerate}
\item[(a)] $\widehat P\succeq\big(\lambda_{\min}(Q)-\delta_s\big)I\pd$;
\item[(b)] $A_K\T\widehat P A_K-\widehat P\preceq-\alpha_s I$ with
$\alpha_s:=\lambda_{\min}(Q)-\big(1+\lVert
A_K\rVert^{2}\big)\delta_s>0$; hence $\widehat V(x)=x\T\widehat Px$ is a
positive-definite Lyapunov function certifying global exponential
stability of $A_K$;
\item[(c)] every sublevel set $\widehat\Omega_c=\{x:\,x\T\widehat Px\le c\}$
is positively invariant under $A_K$. Given $h_1,\dots,h_p\in\mathbb R^n\setminus\{0\}$
and $\bar y_1,\dots,\bar y_p>0$, one has
$\widehat\Omega_c\subseteq\mathcal X:=\{x:\,h_j\T x\le\bar y_j,\ j=1,\dots,p\}$
if and only if $c\le\widehat c^{\,\star}
:=\min_{1\le j\le p}\bar y_j^{\,2}\big/\big(h_j\T\widehat P^{-1}h_j\big)$.
Moreover,
\begin{equation}\label{eq:cineq}
	\big(1-\delta_s/\lambda_{\min}(Q)\big)c^\star_K\le\widehat c^{\,\star}\le\big(1+\delta_s/\lambda_{\min}(Q)\big)c^\star_K ,
\end{equation}
where $c^\star_K$ is the same threshold computed with $P_K$.
\end{enumerate}
\end{proposition}
\begin{proof}
Write $E:=\widehat P-P_K$, so $\lVert E\rVert\le\delta_s$.
(a) From the evaluation equation,
$P_K=Q+K\T RK+A_K\T P_KA_K\succeq Q\succeq\lambda_{\min}(Q)I$; Weyl's
inequality then gives
$\lambda_{\min}(\widehat P)\ge\lambda_{\min}(Q)-\delta_s>0$ by
\eqref{eq:deltas}.

(b) Decompose
\[
A_K\T\widehat PA_K-\widehat P
=\underbrace{\big(A_K\T P_KA_K-P_K\big)}_{=\,-(Q+K\T RK)\;\preceq\;-Q}
+\;A_K\T EA_K-E
\;\preceq\;-\lambda_{\min}(Q)\,I
+\big(\lVert A_K\rVert^{2}+1\big)\delta_s\,I
=-\alpha_s I .
\]
Together with (a), $\widehat V$ is positive definite and decreases by
at least $\alpha_s\lVert x_k\rVert^{2}$ at each step, the standard
discrete-time Lyapunov certificate of global exponential stability.

(c) Invariance is immediate from
$\widehat V(x_{k+1})\le\widehat V(x_k)$ in (b). For the containment,
$\widehat\Omega_c$ is an ellipsoid because $\widehat P\pd$ by (a), and
its support function in the direction $h_j$ is
$\max_{x\in\widehat\Omega_c}h_j\T x=\sqrt{c\,h_j\T\widehat P^{-1}h_j}$.
Hence $\widehat\Omega_c\subseteq\mathcal X$ if and only if
$\sqrt{c\,h_j\T\widehat P^{-1}h_j}\le\bar y_j$ for every $j$; since
$\bar y_j>0$, this is equivalent to
$c\le\bar y_j^{\,2}/\big(h_j\T\widehat P^{-1}h_j\big)$ for every $j$,
that is, to $c\le\widehat c^{\,\star}$. For \eqref{eq:cineq}, note that
$\delta_s<\lambda_{\min}(Q)$ by \eqref{eq:deltas}. Since
$P_K\succeq\lambda_{\min}(Q)I$ (proof of (a)),
$-\delta_sI\preceq E\preceq\delta_sI$ gives
$\big(1-\tfrac{\delta_s}{\lambda_{\min}(Q)}\big)P_K\preceq\widehat P
\preceq\big(1+\tfrac{\delta_s}{\lambda_{\min}(Q)}\big)P_K$. All three
matrices are positive definite, so inversion reverses the order:
\[
\Big(1+\tfrac{\delta_s}{\lambda_{\min}(Q)}\Big)^{-1}P_K^{-1}
\preceq\widehat P^{-1}\preceq
\Big(1-\tfrac{\delta_s}{\lambda_{\min}(Q)}\Big)^{-1}P_K^{-1}.
\]
Evaluating these quadratic forms at each $h_j$ and taking the minimum
over $j$ gives \eqref{eq:cineq}.
\end{proof}

\begin{remark}\label{rem:monitor}
	\Cref{prop:safehat} can be applied with a learned action-value matrix.
	As in \Cref{rem:estimates}, the matrix
	$\widehat P:=\begin{bsmallmatrix}I\\-K\end{bsmallmatrix}\T
	\widehat H\begin{bsmallmatrix}I\\-K\end{bsmallmatrix}$ built from an
	estimate with $\lVert\widehat H-H_K\rVert\le\delta_H$ satisfies
	$\lVert\widehat P-P_K\rVert\le\big(1+\lVert K\rVert^{2}\big)\delta_H$,
	so \eqref{eq:deltas} becomes an explicit accuracy requirement on the
	critic. The threshold $\widehat c^{\,\star}$ of item (c) depends only
	on $\widehat P$ and the constraint data. The threshold
	\eqref{eq:deltas} and the margin $\alpha_s$ depend on
	$\lVert A_K\rVert$, but both can be replaced by data-only quantities at
	some loss. From $A_K\T P_KA_K\preceq P_K-Q$ one gets
	$1+\lVert A_K\rVert^{2}\le\lVert P_K\rVert/\lambda_{\min}(Q)$, so
	\eqref{eq:deltas} holds whenever
	$\delta_s<\lambda_{\min}(Q)^{2}/\lVert P_K\rVert$, and
	$\alpha_s\ge\lambda_{\min}(Q)-\lVert P_K\rVert\delta_s/\lambda_{\min}(Q)$,
	where $\lVert P_K\rVert\le\lVert\widehat P\rVert+\delta_s$. The loss can
	be large: at $K=K^{\star}$ on the plant of \cref{sec:numerical}, the
	threshold drops from $0.56$ to $1.1\times10^{-3}$.
	
	The hypothesis that $K$ is stabilizing, on the other hand, cannot be
	verified from data. Observing that $x\T\widehat Px$ decreases with
	margin $\alpha\lVert x\rVert^{2}$, for some
	$\alpha\in(0,\lambda_{\min}(Q))$, along finitely many trajectories is a
	necessary condition for item (b), but it does not imply it, because (b)
	requires the decrease at every $x$. A safe region obtained in this way
	is therefore only monitored, in the sense discussed after
	\Cref{prop:basin}.
\end{remark}

\section{Numerical Validation}\label{sec:numerical}
\begin{figure}[t]
\centering
\includegraphics[width=\linewidth]{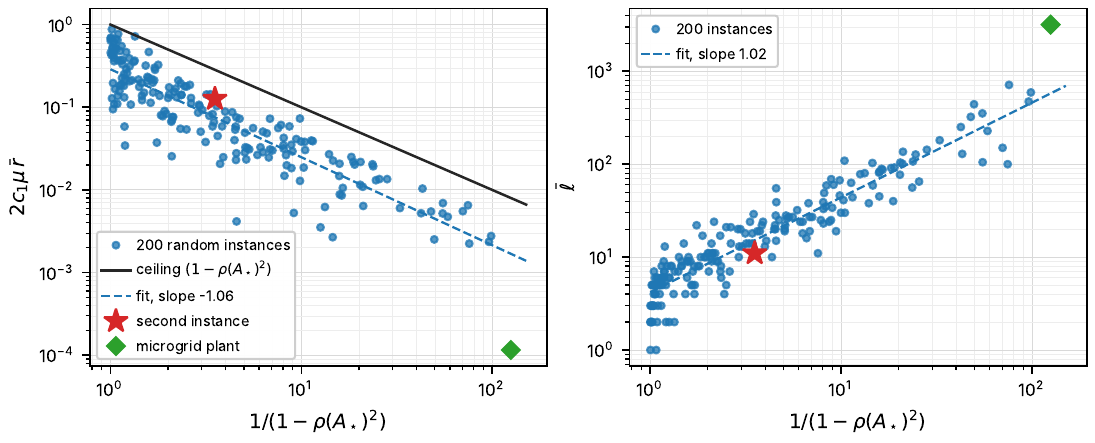}
\caption{Two hundred random instances. Left: $2c_1\mu\bar r$ against
$1/(1-\spec(A_{\star})^{2})$, with the ceiling \eqref{eq:ceiling} (solid)
and the log--log fit (dashed). Right: $\bar\ell$ against the same
quantity. The two named plants are marked.}\label{fig:sweep}
\end{figure}

This section tests the predictions of \Cref{thm:inexactPI} and
\Cref{prop:sharp} and measures the conservatism of the certified
constants on a reduced model of an inverter-based distributed generation
unit, the \emph{microgrid plant}, on a better-conditioned instance, and
on $200$ random instances. The numbers reported for the two named
instances, including those quoted in earlier sections, and
\Cref{fig:floors} are produced by the ancillary script
\texttt{audit\_sec6.py}; the random-instance study and \Cref{fig:sweep}
are produced by \texttt{sweep.py}.

\subsection{The microgrid plant}\label{sec:plant}
The state is $x=[i_{td},i_{tq},i_{Ld},v_d]\T$ (inverter-side filter
currents in the $dq$ frame, load current and $d$-axis voltage at the
point of common coupling) and the input is the $d$-axis inverter
terminal voltage $u=v_{td}$, so that $n=4$ and $m=1$. In a
voltage-oriented frame ($v_q=0$),
\begin{equation}\label{eq:AcBc}
\setlength{\arraycolsep}{2.5pt}
\begin{gathered}
A_c=\begin{bmatrix}
-R_t/L_t & \omega_0 & 0 & -1/L_t\\
-\omega_0 & -R_t/L_t & 0 & 0\\
0 & 0 & -R_l/L_l & 1/L_l\\
1/C_f & 0 & -1/C_f & -1/(R_pC_f)
\end{bmatrix},\\[2pt]
B_c=\begin{bmatrix}1/L_t & 0 & 0 & 0\end{bmatrix}\T,
\end{gathered}
\end{equation}
with $\omega_0=2\pi f_0$ and the values of \Cref{tab:params}; $(A,B)$ is
the zero-order-hold discretization at $T_s$, and $Q=10I_4$, $R=1$. The
open-loop eigenvalues have moduli $\{0.9996,0.9996,0.9894,0.9894\}$, so
the plant is nearly marginally stable, which makes value iteration slow
and $\lVert P^{\star}\rVert$ large. The model is a reduced benchmark:
it keeps only the $d$-axis voltage and the load current, and its load
branch has no $\omega_0$ cross-coupling, so it does not reproduce the
physical $dq$ steady state of the load. None of the conclusions below
depends on its physical fidelity.

\begin{table}[t]
\caption{Plant parameters used in \eqref{eq:AcBc}.}
\label{tab:params}
\centering\small
\begin{tabular}{@{}llll@{}}
\toprule
$R_t$ & $1.5\,$m$\Omega$ & $R_l$ & $0.3515\,\Omega$\\
$L_t$ & $300\,\mu$H & $L_l$ & $111.9\,$mH\\
$C_f$ & $62.855\,\mu$F & $f_0$ & $60\,$Hz\\
$R_p$ & $76\,\Omega$ & $T_s$ & $100\,\mu$s\\
\bottomrule
\end{tabular}
\end{table}

\subsection{Certified constants and their conservatism}\label{sec:constnum}
The constants of \eqref{eq:constants} evaluate to
\begin{equation}\label{eq:constnum}
\begin{gathered}
\lambda_Q=10,\quad \lambda_R=1,\quad \mu=5.781,\quad a=4.113,\\
b=0.3953,\quad \kappa=9.031\times10^{3},\quad c_1=1.626,\\
\nu=7.359\times10^{3},\quad \nu_{\bar r}=8.632\times10^{3},\quad
c_2=4.990\times10^{4},\\
\bar r=6.16\times10^{-6},\quad
\bar\delta=1.90\times10^{-6},\quad
\bar\varepsilon=2.77\times10^{-5},
\end{gathered}
\end{equation}
with the $\nu$ branch of $c_2(r)$ active and the Neumann condition
satisfied with $\nu(2ab\bar r+b^{2}\bar r^{2})=0.147$. The $\kappa$
branch alone would make $c_2$, $1/\bar r$ and $1/\bar\delta$ worse by a
factor $1.89\times10^{4}$. The lower-bound constants of
\eqref{eq:lowconst} are $\eta=1.553$, $\underline\delta=9.06\times10^{-7}$
and $\underline c=0.1344$.

The two terms in the definition of $\bar r$ behave very differently. The
stability term $\sqrt{\lambda_Q/(2\mu)}=0.930$ is within a factor $1.4$
of the empirical stabilizing radius around $K^{\star}$ ($1.33$, the
minimum over $2{,}000$ random gain directions). The contraction term
$1/(2c_1c_2)$ confines $\bar r$ to order $10^{-6}$, but it is close to
what the plant allows: the exact worst-case value gap,
$\sup_{\Delta}\lVert P_K-P^{\star}\rVert/\lVert\Delta\rVert^{2}
=4.197\times10^{4}$, is only a factor $1.19$ below $c_2$, of which $1.17$
comes from the growth of $\nu$ to $\nu_{\bar r}$ over the ball and
$1.014$ from passing between the Frobenius and spectral norms. The
$\kappa$ branch would overestimate the same quantity by
$2.25\times10^{4}$, because $\kappa^{2}$ applies
$\lambda_QI\preceq P^{\star}\preceq\lVert P^{\star}\rVert I$ once for
each factor $\lVert A_K^{\,t}\rVert$, whereas $\nu$ measures the decay in
one step.

Part of the smallness of $\bar r$ cannot be removed by any refinement of
the bounds. Evaluating \eqref{eq:DAREpolicy} at a unit eigenvector of
$A_{\star}$ for an eigenvalue of modulus $\spec(A_{\star})$ gives
$\kappa\ge1/(1-\spec(A_{\star})^{2})=125.0$ in any state coordinates,
and the same argument with $X=2\operatorname{Re}(zz^{\mathsf H})$, $z$ a
unit left eigenvector, shows that $1-\spec(A_{\star})^{2}$ is an
eigenvalue of $\mathcal L_{A_{\star}}$, so that
$\nu\ge1/(1-\spec(A_{\star})^{2})$ as well. Since $\nu_r\ge\nu$ and
$2\kappa^{2}\ge\kappa$, whichever branch is active,
\begin{equation}\label{eq:ceiling}
\bar r\;\le\;\frac{1-\spec(A_{\star})^{2}}{2c_1\mu}\;=\;4.25\times10^{-4}
\end{equation}
here, a factor $69.0=58.8\times1.17$ above the actual $\bar r$, the two
factors being the non-normality of $A_{\star}$ ($\nu=7{,}359$ against
$125.0$) and the ratio $\nu_{\bar r}/\nu$. Non-normality also enters
$c_1=ab/\lambda_R$, since $a=4.113$ against $\spec(A_{\star})=0.9960$.

The estimates of \Cref{rem:estimates} that avoid $P^{\star}$ are vacuous
on this plant. Without $A_{\star}$ the $\nu$ branch is lost, and the
surrogates, even with the exact value of $\lVert P^{\star}\rVert$, give
$\hat r=1.7\times10^{-17}$; the surrogate for $\mu$ alone,
$\lVert R\rVert+b^{2}\lVert P^{\star}\rVert$, is $2.44\times10^{3}$ times
too large, because $B$ is nearly orthogonal to the dominant
eigendirection of $P^{\star}$. The data-only bounds from $H_K$ near
$K^{\star}$ are better, since $\mu\le\lVert H_{K,uu}\rVert$ is exact to
three digits there, but still give only $\hat r=8.1\times10^{-12}$. On
the instance of \cref{sec:second} the same estimates lose a factor
between $17$ and $108$ in $\hat r$, depending on the route and on the
bound used for $\lVert P^{\star}\rVert$.

\subsection{The switching rule}\label{sec:switchnum}
The margin $\bar\varepsilon$ satisfies
$\bar\varepsilon\le1-\spec(A_{\star})=4.01\times10^{-3}$ with a factor
$145$ to spare. With $\varepsilon_{\mathrm{stab}}=\bar\varepsilon$ the
hybrid scheme switches at $\ell^{\star}=1$ and PI terminates in $9$
Newton steps, whereas pure VI needs $3{,}657$ sweeps to reach the
residual tolerance $10^{-10}$ (here and below, a sweep count is the
index of the last sweep whose increment exceeds the tolerance). The
index $\bar\ell$ of
\Cref{prop:basin}(a) is $3{,}176$. Since only stabilization is
certified at $\ell^{\star}$, the relevant comparison for $\bar\ell$ is
the first sweep $\ell_{\mathcal G}=1{,}907$ whose greedy gain lies in
$\mathcal G$, which $\bar\ell$ overestimates by a factor $1.67$. The gap
between the two guarantees is large in terms of the gain: the gain
accepted at $\ell^{\star}$ lies $1.42\times10^{6}$ certified radii away
from $K^{\star}$. Relative to pure VI, switching at $\ell^{\star}$,
$\ell_{\mathcal G}$ and $\bar\ell$ saves factors $366$, $1.92$ and
$1.15$, and only the last is covered by the guarantees for inexact PI.
The observable test introduced after \Cref{prop:basin} fires at $\bar\ell$,
since $g_\ell$ and $\lVert P_\ell-P^{\star}\rVert$ agree to nine digits
there, provided its threshold $\bar r/c_1=3.79\times10^{-6}$ is known;
with $P^{\star}$-free constants the threshold falls below $10^{-12}$ and
the test cannot be run on this plant.

The slow value iteration and the small basin have a common cause. The
derivative of the Riccati map at $P^{\star}$ is
$X\mapsto A_{\star}\T XA_{\star}$, so the tail rate of VI is
$\spec(A_{\star})^{2}=0.99200$ (measured $0.9917$), and about
$\ln(1/\varepsilon)/(1-\spec(A_{\star})^{2})$ sweeps are needed to reach
a tolerance $\varepsilon$, which gives $2{,}988$ against the measured
$\bar\ell=3{,}176$. Thus $\bar\ell$ grows like
$1/(1-\spec(A_{\star})^{2})$ while $\bar r$ is bounded by a multiple of
$1-\spec(A_{\star})^{2}$. In practice, $\bar\varepsilon$ and
$\sqrt{\lambda_Q/(2\mu)}$ are accurate enough to be used as they are,
and remain usable without $P^{\star}$ (the estimated margin still
triggers the switch at $\ell=1$), whereas $\bar r$ and $\bar\delta$ are
worst-case quantities whose role is to make the theory explicit.

\subsection{Error floors under a worst-case perturbation}\label{sec:floors}
Since $2c_4\delta_H$ bounds the gain floor for every admissible error,
the measured floor should also correspond to a worst case. Write
$\widehat H_\ell-H_{K_\ell}=\delta_H\Xi$ with $\Xi$ symmetric and
$\lVert\Xi\rVert\le1$. Since $P_{K_\ell}=P^{\star}+O(e_\ell^{2})$ by
\Cref{lem:expansion}, the fixed point of the inexact improvement
satisfies
\begin{equation}\label{eq:firstorder}
\frac{\lVert K_\infty-K^{\star}\rVert}{\delta_H}
\;\to\;
\big\lVert S^{-1}\big(\Xi_{ux}-\Xi_{uu}K^{\star}\big)\big\rVert
\quad\text{as }\delta_H\downarrow0 ,
\end{equation}
uniformly in $\Xi$, and the maximum of the right-hand side over the
admissible set is
\begin{equation}\label{eq:ctrue}
c_{\mathrm{true}}
=\frac{\sqrt{1+\lVert K^{\star}\rVert^{2}}}{\lambda_{\min}(S)} .
\end{equation}
Indeed, with $T:=[\,I\;\;{-}K^{\star\T}\,]\T\in\R^{(n+m)\times n}$ the
right-hand side equals $\lVert S^{-1}[\Xi_{ux}\;\Xi_{uu}]\,T\rVert$,
which is at most $\lVert S^{-1}\rVert\,\lVert T\rVert$ because a block
row of a matrix of norm at most one has norm at most one. Equality holds
for the following choice. Let $w$ be a unit eigenvector of $S$ for
$\lambda_{\min}(S)$, put $e_u:=(0,w)\in\R^{n+m}$, and let $z$ be a
dominant left singular vector of $T$, so that $Tv=\lVert T\rVert z$ for
some unit vector $v$. With $p$ and $q$ the normalizations of $e_u+z$ and
$e_u-z$, set $\Xi^{\star}:=pp\T-qq\T$. Since $\lVert z\rVert=\lVert
e_u\rVert$, the vectors $p$ and $q$ are orthogonal, so $\Xi^{\star}$ is
symmetric with eigenvalues $\{1,-1,0,\dots,0\}$, and a direct computation
gives $\Xi^{\star}z=e_u$. The last block row of $\Xi^{\star}$ therefore
maps $Tv$ to $\lVert T\rVert w$, which $S^{-1}$ maps to
$\lVert T\rVert w/\lambda_{\min}(S)$, and
$\lVert T\rVert^{2}=\lVert I+K^{\star\T}K^{\star}\rVert
=1+\lVert K^{\star}\rVert^{2}$. Here $c_{\mathrm{true}}=1.4315$; the best of $2\times10^{4}$ random
symmetric directions reaches $98.8\%$ of it.

\begin{figure}[t]
\centering
\includegraphics[width=.62\linewidth]{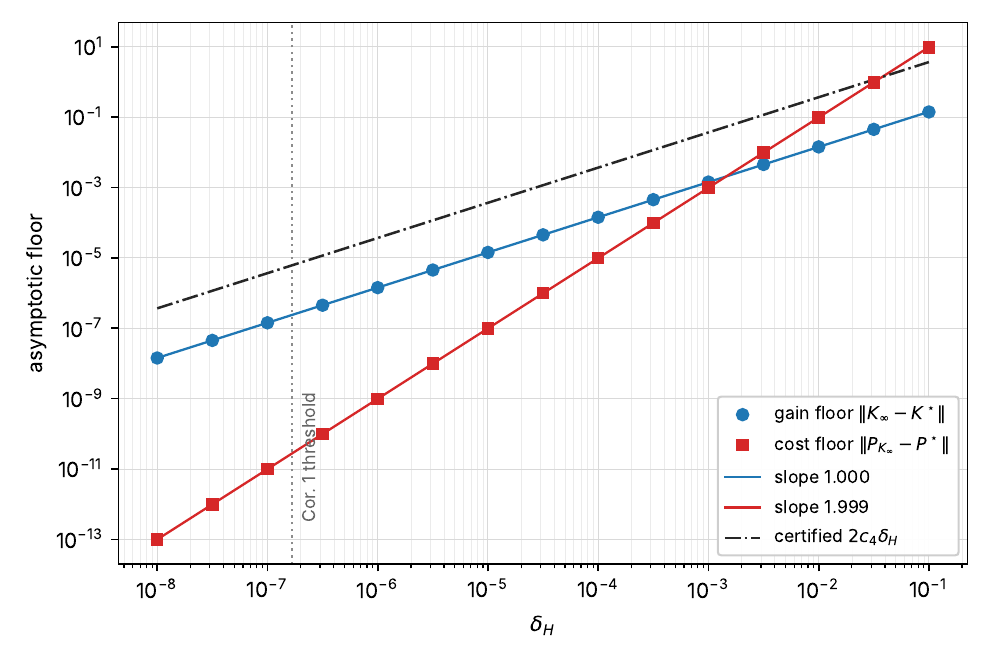}
\caption{Error floors of inexact policy iteration under
$\widehat H=H_{K}+\delta_H\Xi^{\star}$, in $50$-digit arithmetic. The
gain floor scales as $\Theta(\delta_H)$ (slope $1.000$) and the cost
floor as $\Theta(\delta_H^{2})$ (slope $1.999$). The certified bound
$2c_4\delta_H$ lies a factor $25.7$ to $26.2$ above the gain floor; the
dotted line marks the largest $\delta_H$ covered by \Cref{cor:mfH}.}
\label{fig:floors}
\end{figure}

Injecting $\widehat H=H_{K_\ell}+\delta_H\Xi^{\star}$ for
$\delta_H\in[10^{-8},10^{-1}]$, with $60$ iterations started at
$K^{\star}$, gives the floors of \Cref{fig:floors}, with fitted slopes
$1.000$ (gain) and $1.999$ (cost) over seven decades. The computation
uses $50$-digit arithmetic because the round-off error of a
double-precision Riccati solution at
$\lVert P^{\star}\rVert\approx9\times10^{4}$ would hide the cost floors
in the lower part of the range. \Cref{cor:mfH} certifies
$\delta_H\le1.67\times10^{-7}$, the first $1.22$ decades; the exponents
persist far beyond the certified range. The ratio between the certified
and measured gain floors stays between $25.75$ and $26.18$, and its
limit $2c_4/c_{\mathrm{true}}=25.75=2\cdot11.56\cdot1.11$ splits into the
geometric series, the bound $\lVert\widehat H_{uu}^{-1}\rVert\le
2/\lambda_R$ and the triangle inequality, none of which involves
$\kappa$. The cost bound behaves differently. The measured cost floor is
$990.9\,\delta_H^{2}$ and the certified one
$4c_2c_4^{2}\delta_H^{2}=6.78\times10^{7}\,\delta_H^{2}$, a ratio
$6.84\times10^{4}=(2c_4/c_{\mathrm{true}})^{2}\cdot103.2$. The second
factor is $1.19\times86.8$: $1.19$ is slack in \eqref{eq:valuegaptwo},
while $86.8$ is the ratio between the worst-case value gap and the value
gap $483.6$ realized in the direction selected by the fixed point, and is
not slack in the bound. The early-stopping argument of
\Cref{rem:sharpread} is also borne out: at $\delta_H=10^{-2}$
the relative gain error is $1.7\times10^{-3}$ and the relative cost
degradation $1.1\times10^{-6}$. Since $\Xi^{\star}$ is indefinite, the
experiment falls under the relaxed setting of \Cref{rem:psd}.

\subsection{Attainment of the lower bounds}\label{sec:lownum}
Here $\eta/(ab)=0.956$, close to its maximum $1$, and the certified band
for the gain floor has width $2c_1/\underline c=24.2$. Running the oracle
of the proof of \Cref{prop:sharp} at $\delta=\underline\delta$,
$\underline\delta/10$ and $\underline\delta/100$ in $50$-digit arithmetic
gives in all three cases the gain floor $0.2687151\,\delta$, which matches
$\eta\delta/\mu$ to seven digits and equals $2.0000\,\underline c\,
\delta$: \eqref{eq:sharp} is tight up to the factor $2$ lost in its
proof. The measured cost floor, $81.47\,\delta^{2}$, lies
$4.5\times10^{3}$ above the certified lower bound and $6.5\times10^{3}$
below the certified upper bound, the asymmetry with the gain being again
due to the value-gap constant.

\subsection{A better-conditioned instance}\label{sec:second}
The warm start is most useful when $\spec(A_{\star})$ is far enough from
$1$ for $\bar r$ to be of reasonable size but close enough for VI to be
slow. The instance (found by random search)
\[
\setlength{\arraycolsep}{2.5pt}
\begin{gathered}
A=\begin{bmatrix}
\phantom{-}0.375811 & \phantom{-}0.669088 & -0.164352\\
-0.123985 & \phantom{-}0.556441 & -0.706277\\
-1.228914 & \phantom{-}0.320526 & -0.544161
\end{bmatrix},\\[3pt]
B=\begin{bmatrix}
-1.920341 & -0.814054\\
-0.467598 & -1.193202\\
-1.492464 & \phantom{-}0.036638
\end{bmatrix},\quad
\begin{aligned}
&Q=I_3,\quad R=100I_2,\\
&n=3,\quad m=2,
\end{aligned}
\end{gathered}
\]
has $\spec(A)=0.9900$ and $\spec(A_{\star})=0.8463$, so
$1/(1-\spec(A_{\star})^{2})=3.525$, nearly attained by $\nu=3.603$. With
$\mu=129.2$, $a=1.450$, $b=2.646$, $\kappa=6.327$ and $c_1=0.03837$, the
$\nu$ branch is again active and gives $c_2=1{,}023$,
$\bar r=1.274\times10^{-2}$ and $\bar\delta=0.1660$, that is, $13.3\%$
of $\lVert K^{\star}\rVert$ and $2.6\%$ of $\lVert P^{\star}\rVert$.
Pure VI needs $73$ sweeps; the test \eqref{eq:switch} fires at
$\ell^{\star}=2$ (here $K_{P_0}=0$ does not pass it), the greedy gain
enters $\mathcal G$ at $\ell_{\mathcal G}=8$ against the certified
$\bar\ell=11$, and PI terminates in $3$ further steps, a certified
speed-up of $73/14=5.21$.

\subsection{Random instances}\label{sec:random}
We drew $200$ instances $(A,B,I_n,10^{u}I_m)$ with $n\in\{2,\dots,6\}$,
$m\in\{1,\dots,n\}$ and standard normal entries, rescaling $A$ so that
$\spec(A)=1\mp10^{-s}$ with $s$ stratified over $[0.15,3.5]$ (half of the
instances open-loop unstable) and $u$ increasing with $s$ from $-1$ to
$4$. No instance was discarded. The realized range of
$1/(1-\spec(A_{\star})^{2})$ is $[1.00,98.5]$.

The ceiling \eqref{eq:ceiling} holds on all instances, with median slack
$3.47$, and its exponent is attained: a log--log fit gives
$2c_1\mu\bar r\propto(1-\spec(A_{\star})^{2})^{1.06}$ ($R^{2}=0.80$),
while $\bar\ell$ grows as the $1.02$ power of
$1/(1-\spec(A_{\star})^{2})$ ($R^{2}=0.88$). The certified handover at
$\bar\ell$ is faster than pure VI on all $200$ instances, by a median factor
$3.41$ and up to $17.2$, and $\bar\delta$ exceeds the error of a
double-precision policy evaluation by more than $10^{7}$ on every
instance. The microgrid plant lies at the edge of the ensemble: its
slack against the ceiling, $69.0$, and its ratio
$\bar r/\lVert K^{\star}\rVert=7.5\times10^{-7}$ are the most extreme of
all, whereas the second instance, with $\bar r/\lVert K^{\star}\rVert
=0.133$, is at the $83$rd percentile.

\section{Conclusion}\label{sec:conclusion}
For the undiscounted discrete-time LQR, we have shown how
policy-evaluation errors propagate through policy iteration, with
explicit constants and with bounds from both sides. Near the optimal
gain, the inexact iteration remains in an explicit invariant ball with a
uniform spectral margin and converges linearly to a gain floor of order
$\Theta(\delta)$ and a cost floor of order $\Theta(\delta^{2})$. The
same constants certify a threshold for switching from value to policy
iteration that removes the need for a stabilizing initial gain, together
with a test for entry into the certified basin whose residual is
observable and free of $P^{\star}$. The guarantees extend to the
action-value level with an oracle of no fixed sign, and safety
certificates built from an inexact value matrix remain valid with
explicitly degraded margins.

The exponents are sharp by \Cref{prop:sharp}, and the experiments
reproduce them over seven decades of the evaluation error. The
constants are conservative, but the numerical study identifies where
the conservatism lies. The gain floor is bracketed within a factor that
involves no power of $\kappa$, the lower bound is attained up to the
factor $2$ lost in its proof, and the remaining conservatism is
concentrated in the value-gap constant, which the norm of the inverse
Stein operator brings close to its worst-case value. Beyond this point,
the certified basin is limited by the plant: when the contraction term
is active, the certified radius is inversely
proportional to the value-gap constant, and on a nearly marginally
stable, strongly non-normal plant this constant is large: the bound
$\kappa\ge1/(1-\spec(A_{\star})^{2})$ holds in any state coordinates. On
the same plant the $P^{\star}$-free estimates of $\bar r$ and
$\bar\delta$ are vacuous, while on a well-conditioned plant they lose
one to two orders of magnitude. Enlarging the certified basin on such
plants will require a different mechanism, such as continuation or an
estimate that is not uniform over the ball, rather than a sharper
constant. A natural next step is to carry out the same two-sided
analysis for the $\lambda$-weighted recursion of \cite{Yang2023}, whose
composite Bellman operator interpolates between value and policy
iteration.

\end{document}